\documentclass[11pt]{article}
\usepackage[letterpaper,margin=1.05in]{geometry}
\usepackage[T1]{fontenc}
\usepackage{times,amsmath,amssymb,amsthm,microtype,booktabs,mathtools,graphicx}
\usepackage[round,authoryear]{natbib}
\usepackage{xcolor}
\usepackage[colorlinks=true,allcolors=blue]{hyperref}
\newtheorem{theorem}{Theorem}
\newtheorem{lemma}[theorem]{Lemma}
\newtheorem{proposition}[theorem]{Proposition}
\newtheorem{corollary}[theorem]{Corollary}
\newcommand{\proofend}{\qed}
\title{Beyond KL Divergence in Sequential Experiment Design}
\author{Cheng Peng, Jingjun Cheng}
\date{}
\hypersetup{pdfauthor={Cheng Peng, Jingjun Cheng},pdftitle={Beyond KL Divergence in Sequential Experiment Design},bookmarksnumbered=true}
\newcommand{\diag}{\operatorname{diag}}
\newcommand{\kl}{\operatorname{kl}}
\newcommand{\ind}{\mathbf 1}
\newcommand{\norm}[1]{\lVert#1\rVert}
\newcommand{\E}{\mathbb E}
\newcommand{\PP}{\mathbb P}
\newcommand{\R}{\mathbb R}
\newcommand{\one}{\mathbf 1}
\newcommand{\Cov}{\operatorname{Cov}}
\newcommand{\ri}{\operatorname{ri}}
\newcommand{\spn}{\operatorname{span}}
\newcommand{\ran}{\operatorname{ran}}
\newcommand{\tr}{\operatorname{tr}}
\newcommand{\W}{\mathcal W}
\newcommand{\M}{\mathcal A}
\newcommand{\HH}{\mathcal H}
\newcommand{\D}{\mathcal D}

\usepackage{etoolbox,refcount}
\newcommand{\Ex}{\mathcal E}
\newcommand{\Slack}{\mathcal R_\tau}
\newcommand{\Clock}{\mathcal V}
\newcommand{\barS}{\bar S}
\newcommand{\scaleB}{s_b}
\newcommand{\Zrep}{Z^{\mathrm{rep}}}
\newcommand{\nup}{\widetilde{\nu}}
\newcommand{\Kern}{\mathsf K}
\begin{document}
\maketitle
\makeatletter
\newcommand{\guidefolio}{%
  \ifnum\value{page}=\getpagerefnumber{guide:proofs}\relax
    \thepage
  \else
    \hyperref[guide:proofs]{\textcolor{black}{\thepage}}%
  \fi}
% Numbered footers return to the appendix guide.
\patchcmd{\@oddfoot}{\thepage}{\guidefolio}{}{}
\patchcmd{\@evenfoot}{\thepage}{\guidefolio}{}{}
\patchcmd{\ps@plain}{\thepage}{\guidefolio}{}{}
\makeatother
\begin{abstract}
In sequential experiment design, replacing an experiment by one with
the same KL table preserves the leading sample size $B/C$ at error
level $\delta$, where $B=\log(1/\delta)$.
We establish two sharp thresholds for the excess over $B/C$.
At a fixed truth, KL determines the excess order through four hypotheses.
At five, identical KL tables allow both $\Theta(B^{1/4})$ and $\Theta(\sqrt B)$.
Adding covariance ranges gives a complete classification through five.
At six, for any $0<\xi_0<1/8$, we realize every excess order
$\Theta(B^\xi)$, $\xi\in[\xi_0,1/8]$, at the target and in minimax sample
size, keeping the KL table, marginal laws and covariance ranges of the
target log likelihood vectors fixed. Deleting either of two KL-equivalent
experiments or prescribing their sequence forces $\Theta(B^{1/8})$.
The choice controls the noise generated while correcting a realized deficit.
In any finite menu, deletion costs $O(1)$ expected draws at the target
if the experiment's joint moments through degree four lie in the convex
hull of those retained.
\end{abstract}

\section{Introduction}
Two experiments give a learner the same expected log evidence for every
ordered pair of hypotheses. Can the learner discard one of them?

At error level $\delta=e^{-B}$, either choice preserves the leading sample size
$B/C$, where $C$ is the best rate of gathering evidence against all rivals
\citep{Chernoff1959,Nitinawarat2013}. But evidence against different rivals
accumulates unevenly. The cost of making up a shortfall against one rival
can change the order of the \emph{excess} over $B/C$.

A sensor monitors two sites for a signal of either sign. Together with
absence this gives five hypotheses. One scan shares a random calibration
level across sites. Another draws the levels independently with the same
marginals. In our example (Section~\ref{sec:examples}) the scans have identical KL
tables. With four auxiliary settings available in both cases, the optimal
expected sample size under absence is
\[
 \begin{array}{ll}
 B/C+\Theta(B^{1/4}) & \text{with the shared scan},\\
 B/C+\Theta(\sqrt B) & \text{with the independent scan}.
 \end{array}
\]
The shared scan alone attains $C$. An optimal allocation can thus give
all four auxiliary settings zero weight. Yet any test with $o(\sqrt B)$
excess under absence must use these settings a total of $\Omega(\sqrt B)$
times with probability bounded away from zero (Section~\ref{sec:controlcomparison}).

\paragraph{Two sharp thresholds.}
Group experiments by their directed KL tables. The goal is to preserve
the excess order at one truth while controlling error under every truth.
\begin{center}
\begin{tabular}{@{}ll@{}}
\toprule
Hypotheses & Choice within each KL group\\
\midrule
Up to four & Any representative suffices.\\
Five & One suffices, but the choice can matter.\\
Six & Both members of a two-experiment group can be essential.\\
\bottomrule
\end{tabular}
\end{center}

\paragraph{Noise from correction.}
Why is the excess so much smaller than the number of corrective draws?
The shared scan keeps the two sites' totals of log evidence equal.
Within a site, the evidence against the two signs can differ by order $\sqrt B$.
The auxiliary draws correct this imbalance while still gathering evidence
at rate $C$ on average across rivals. Their noise creates a gap of order
$B^{1/4}$ \emph{between} sites. At six hypotheses the mechanism repeats,
giving the successive scales
\[
  \sqrt B \ \longrightarrow\ B^{1/4}\ \longrightarrow\ B^{1/8}.
\]
The learner can sometimes wait for a gap to shrink while collecting evidence.

\paragraph{One dimension.}
Through five hypotheses, means and covariance ranges determine the
excess order (Theorem~\ref{th:five}). In the delicate case a scalar error remains.
Halve the remaining budget at each stage and wait for a zero crossing.
A hit leaves bounded overshoot. Correcting misses costs $O(1)$ in
expectation per stage. In the interior case we show that this
$O(\log B)$ bound is sharp.

If the learner can push the error down while preserving an earlier balance,
it can aim above zero and lower the target at each stage. Only a shortfall
requires a driftless wait. Spacing the targets far enough apart makes
the expected costs sum to $O(1)$.

\paragraph{Two dimensions.}
The learner can choose which coordinate receives more variance.
The rule in Figure~\ref{fig:switch} favors the axis with the larger absolute error. Start at $(m+1/2,m)$ for large $m$, in units of a possible
horizontal jump. Choose $R_1$, favoring the first axis. After a horizontal jump of
$+1$ the learner keeps $R_1$. After $-1$ it switches to $R_2$.
A preassigned list makes the same next choice in both cases.
This single restriction can raise the excess from $\Theta(B^{1/16})$
to $\Theta(B^{1/8})$ (Theorem~\ref{thm:main}).

\paragraph{A guarantee in every dimension.}
Suppose a mixture of the other experiments matches the joint moments
of a given experiment through degree four. Deleting it costs at most
$O(1)$ expected draws at the target, uniformly over initial deficits
(Theorem~\ref{th:joint} and Corollary~\ref{cor:hull}).

\subsection*{Related work}
\paragraph{From allocations to sample sizes.}
The allocation game connects active testing \citep{NaghshvarJavidi2013}
and pure exploration \citep{GarivierKaufmann2016,Degenne2019}.
An allocation gives expected rates of progress against the rivals.
In the two scan menus, even the full region of individual error exponents
under a common expected sample budget is the same
\citep[Theorem~1]{HsuWang2025}. The difference appears when the learner
responds to the shortfall on a particular sample path.

The benchmark matters here. With a fixed observation law under each
hypothesis, \citet{Lorden1977} gives tests whose expected lengths are
within $o(1)$ of the optimum under the corresponding error constraints.
Our question concerns the distance from that optimum to the information
bound. In sequential design, \citet{Keener1984} identifies a Gaussian
correction under regularity, and \citet{LalleyLorden1986} obtain bounded
excess under an inward drift condition. In our shared scan the Gaussian
correction vanishes and the learner cannot push the site gap toward
zero in mean. The fourth root measures what it costs to control that gap.

\paragraph{Feedback and experiment choice.}
\citet[Corollary~5]{NaghshvarJavidiGains2013} quantify adaptivity gains in
the leading term of Bayes risk. A different use of feedback occurs in
channel coding. \citet{WSA2020} switch between capacity-achieving input
distributions with different variances to improve the second-order coding
rate. In Theorem~\ref{thm:main}, the two repairs have the same mean and
the same total planar variance. Choosing its direction after each
observation can change the power of $B$ in the excess.

\paragraph{Comparing experiments.}
\citet{Blackwell1953} compares experiments across tasks.
For terminal experiment reproduction, \citet[OA.1.1]{LiLiu2026}
show how dependence changes a square-root coefficient. Here the
entire directed KL table can stay fixed while the \emph{order} of the
identification excess changes. For a positive guarantee we compare
the cost of completing the same evidence request in two menus.
This allows each learner to choose its own policy.

Sections~\ref{sec:neighbours}--\ref{sec:comparisonliterature} give
detailed comparisons. See also the \hyperref[guide:proofs]{proof guide}.

\section{The information bound and its Gaussian correction}\label{sec:model}
At each step the learner uses the past and private randomness to select
an experiment $a$ from a finite menu $\M$. Under hypothesis
$i\in\{0,\ldots,r\}$, $r\ge1$, the learner receives a fresh observation
with law $P_i^a$. For each experiment the laws are mutually absolutely
continuous with bounded log likelihood ratios. For each pair of distinct
hypotheses, at least one experiment distinguishes them.

A test has a stopping time $\tau$, almost surely finite under every hypothesis,
and declares $\widehat i$. Write $\PP_i,\E_i$ for probability and expectation
under $i$, suppressing the policy and often the index $0$.

For $0<\delta<1$, set $B=\log(1/\delta)$ using natural logarithms.
Over tests with $\max_i\PP_i(\widehat i\ne i)\le\delta$, define
$V_i(B)=\inf\E_i\tau$ and $V_{\max}(B)=\inf\max_i\E_i\tau$.

At target $0$, define the scores, mean, information rate and leading sample size by
\[
 X^a_j=\log(dP_0^a/dP_j^a),\quad m_a=\E_0X^a,\quad
 C=\max_{\pi\in\Delta(\M)}\min_{1\le j\le r}\sum_a\pi_a m_{a,j},
 \qquad b=B/C .
\]
Here $\Delta(\M)$ is the probability simplex on $\M$. The KL table lists
$D_{\mathrm{KL}}(P_i^a\Vert P_j^a)$ for all $i,j,a$. Relabeling the target gives
$C_i>0$ for each $i$, with $C_0=C$.

\paragraph{Excess order.}
We compare $\Ex_B=1+(V_0(B)-b)_+$ up to constant factors, grouping
bounded excesses together. For $V_{\max}$ the benchmark is $B/\min_i C_i$.
The model is fixed, so $b^\xi\asymp B^\xi$ as $B\to\infty$.
Constants $c,K>0$ may change. We use the Euclidean norm $|\cdot|$
and write $\one$ for the vector of ones.

\paragraph{Certificates.}
Let $\nu_a$ be the law of $X^a$ under the target and write
$\nu=(\nu_a)_{a\in\M}$. A \emph{certificate} for $x\in\R^r$ is a sampling
and stopping rule whose cumulative raw score reaches or exceeds $x$
in every coordinate at the same stopping time, almost surely under $0$.
Let $U_\nu(x)$ be the infimum of its expected duration under $0$.

Cycling through the menu in a fixed order completes any such
request in expected time $O(1+|x_+|)$. Indeed each coordinate has positive
drift per cycle, so the probability of missing after $n\ge K(1+|x_+|)$
cycles is exponentially small by bounded concentration. Concatenation
gives subadditivity and $|U_\nu(x)-U_\nu(y)|\le K(1+|x-y|)$. The link to testing is
\begin{equation}\label{eq:bridge}
              U_\nu(B\one)\ge b,\qquad V_0(B)=U_\nu(B\one)+O(1).
\end{equation}
\begin{proof}[Proof of \eqref{eq:bridge}]
For an integrable certificate for $B\one$, the expected action counts
$n_a$ satisfy $\sum_a n_a m_a\ge B\one$. Thus $\sum_a n_a\ge b$ by the
definition of $C$. For tests, the change-of-measure bound of
\citet[Lemma~1]{KCG2016} gives $C\E_0\tau\ge B-o(1)$.
To turn a test into a certificate, we also need to control the shortfall $d=(B-\min_j S^{\mathrm{raw}}_{\tau,j})_+$, where
$S^{\mathrm{raw}}_\tau$ is the cumulative score at stopping. For $0\le t\le B$, change of measure on a correct
declaration gives $\PP_0(d>t)\le r e^{-t}+e^{-B}$. For $t>B$ the likelihood maximal inequality gives $\PP_0(d>t)\le r e^{B-t}$. Hence $\E_0 d=O(1)$,
and cycle completion gives $U_\nu(B\one)\le V_0(B)+O(1)$.

Conversely, set $B'=B+\log(2r)$. Run a certificate for $B'\one$
within one draw of optimality, capped at $\lceil B^2\rceil$ draws.
On success declare $0$. Otherwise restart with fresh cycles until
some candidate certifies against all rivals at $B'$. Each phase contributes at most $r e^{-B'}$ to the error by the
likelihood maximal inequality. Under hypothesis $0$, restart has probability $O(1/B)$
by Markov and costs $O(B)$ conditionally. The threshold shift costs $O(1)$
by subadditivity. Thus $V_0(B)\le U_\nu(B\one)+O(1)$.
\end{proof}

As a first upper bound, $\lceil b\rceil$ independent draws from a rate-optimal mixture
leave expected positive deficit $O(\sqrt b)$ by bounded variance. Cycle
completion and \eqref{eq:bridge} give $V_0(B)=b+O(\sqrt b)$.

\paragraph{The price of a Gaussian fluctuation.}\label{sec:gauss}
\citet[Theorem~4.4]{Keener1984} prices a Gaussian fluctuation by a mean plan.
\citet[Sec.~1.2]{MalyutovTsitovich2010} study rank deficiency on the optimal support.
Here the choice among optimal plans can make this price vanish.
Measure evidence in units of $C$, so the threshold becomes $b$.
Write $S$ for cumulative normalized evidence, $\mu_a=m_a/C$, $\Sigma_a=\Cov_0(X^a/C)$ and $E_a=\ran\Sigma_a$.
With $A$ the matrix of columns $\mu_a$, the primal and dual optimal sets are
\[
 \mathcal P=\{\pi\in\Delta(\M):A\pi\ge\one\},\qquad
 \W_0=\{w\in\Delta_r:A^\top w\le\one\}.
\]
Here $\Delta_r$ is the simplex on the $r$ rivals.
For $\pi\in\mathcal P$, fixed counts in proportions $\pi$ give a Gaussian
fluctuation at scale $\sqrt b$. In these units put
\[
 G_\pi\sim N(0,\textstyle\sum_a\pi_a\Sigma_a),\qquad
 \gamma(\pi)=\E\max_{w\in\W_0}(-w^\top G_\pi).
\]
The maximum comes from pricing a deficit $x$ at the mean rates. The cost is
$\ell(x)=\min_{n\ge0:An\ge x}\one^\top n$. Its dual maximizers at $\one$
are precisely $\W_0$. Thus for $|z|\le cb$,
$\ell(b\one-z)=b+\max_{w\in\W_0}(-w^\top z)$, since every other dual
vertex has a fixed gap at $\one$. This prices the most demanding direction
after the fluctuation is observed.

\begin{proposition}[Gaussian completion]\label{prop:gauss}
For any finite menu, if $\mathcal P=\{\pi\}$ then
\[
 V_0(B)=b+\sqrt b\,\gamma(\pi)+o(\sqrt b).
\]
If $\max_{\mathcal P}\gamma=0$ the excess is bounded. An unbounded excess
of order $o(\sqrt b)$ requires
$\min_{\mathcal P}\gamma=0<\max_{\mathcal P}\gamma$,
hence multiple optimal allocations and multiple optimal dual weights.
\end{proposition}

\paragraph{Proof outline.}
For the upper bound under uniqueness, take $\lfloor (b-b^{2/3})\pi_a\rfloor$ draws per action
and use the mean plan for the observed deficit. Its fresh noise costs
$O(b^{1/3})$ in expectation. Conversely, if $M_\tau$ is centered evidence,
every certificate satisfies $\tau-b\ge\max_{w\in\W_0}(-w^\top M_\tau)$.
Uniqueness forces near-optimal counts $b\pi+o_{\PP}(b)$. Replacing these
by deterministic counts in independent streams changes centered evidence
by $o_{\PP}(\sqrt b)$, giving the same Gaussian term
(see Section~\ref{sec:gproof} for the full proof). Even actions of zero optimal weight
can affect $\gamma$. In Section~\ref{sec:neighbours}, deleting two
such actions widens the dual interval from $[2/5,3/5]$ to $[0,1]$ and
multiplies the coefficient by five.

\paragraph{The shared scan.}
Every action has zero mean along the site gap $(1,1,-1,-1)$.
The inward drift used by \citet{LalleyLorden1986} is unavailable.
Since $w_1=w_2$ and $w_3=w_4$ on $\W_0$, this gap spans the dual
contrasts. The scan alone gives $\gamma=0$, while the uniform mixture
of settings gives $\gamma>0$. Correcting within-site deficits creates the
very fluctuation the scan avoids.

\section{A complete classification through five hypotheses}\label{sec:five}
When $\min_{\mathcal P}\gamma=0<\max_{\mathcal P}\gamma$, a learner can avoid noise along
differences of optimal dual weights. We repeat the allocation game
to identify the deficits it can correct without disturbing those contrasts.

\paragraph{Removing noise.}
Start at $\M_0=\M$. For each menu of normalized rate one, form
\[
 \W_i=\{w\in\Delta_r:w^\top\mu_a\le1\ (a\in\M_i)\},\quad
 \HH_i=\spn(\W_i-\W_i),\quad \M_{i+1}=\{a\in\M_i:E_a\perp\HH_i\}.
\]
Restriction $i+1$ succeeds if $\M_{i+1}$ still attains rate one. The empty
menu fails. All experiments remain available to the learner. By minimax, every action $a$
used in an optimal allocation on $\M_i$ satisfies $v^\top\mu_a=1$
for all $v\in\W_i$. Its mean vanishes on $\HH_i$. If $a$ survives,
it preserves these contrasts on every draw.

For $\Pi_i$ the orthogonal projection onto $\HH_i$, a relative ball about
$w\in\ri\W_0$ gives $\max_{v\in\W_0}(w-v)^\top z\asymp|\Pi_0z|$. Thus
\[
 \gamma(\pi)\asymp\sqrt{\E|\Pi_0G_\pi|^2}
 =\left(\sum_a\pi_a\tr(\Pi_0\Sigma_a\Pi_0)\right)^{1/2}.
\]
The first restriction succeeds exactly when $\min_{\mathcal P}\gamma=0$.

\begin{theorem}[Two powers and a logarithm]\label{th:five}
For $r\le4$, the target means and covariance ranges determine
the order of $V_0(B)-b$ by the following rule. For $r\le3$ the full
 directed KL table alone suffices.
\[
\begin{array}{@{}ll@{}}
\toprule
\text{First failed restriction}&\text{Excess}\\
\midrule
1 &\Theta(\sqrt b)\\
2 &\Theta(b^{1/4})\\
3\text{ with }\ri\W_0\cap\ri\W_1\cap\ri\W_2\ne\varnothing&\Theta(\log b)\\
\text{All remaining cases}&O(1)\\
\bottomrule
\end{array}
\]
\end{theorem}
Here $\ri$ denotes relative interior. Appendix~\ref{app:five} gives the
full proof. We outline how the geometry leads to the four cases.

The dual sets are nested. A zero initial space or equality of successive
spaces makes the restriction stationary. Thus before failure the dimensions
increase strictly from at least one. The third failure requires four
rivals and dimensions $(1,2,3)$. The intersection test is constant
over $w\in\ri\W_0$, since a supporting equality there holds on
all of $\W_0$. Thus each step uses linear feasibility and subspace
operations only.

\paragraph{KL suffices through four hypotheses.}
For $r\le3$, a full-support direction in $\HH_0$ can be scaled
to $e_i-\sum_{j\ne i}\alpha_j e_j$ with positive weights summing
to one. On any action used by a surviving optimum this contrast
vanishes identically. The rival densities $L_j=dP_j^a/dP_0^a$ thus satisfy
$L_i=\prod_{j\ne i}L_j^{\alpha_j}$. Equality of integrals forces
all rival laws identical by strict AM--GM. Such an action with
mean $\one$ suffices alone, and KL zeros detect equality. The
only remaining nonzero space is a pair-difference line. A constant
log likelihood difference is zero by normalization, so KL zeros
determine the first restriction. On success the next space is the
same line or the full contrast plane, where the same test applies.

\paragraph{Selecting representatives.}
In each KL group keep an action surviving the most restrictions.
Inductively the means present at each round, hence the dual sets and
failure decisions, stay unchanged at this target. For the original menu
one test attains all target orders simultaneously (Section~\ref{sec:tests}),
so the largest excess order among minimum-rate truths governs the minimax excess.

\paragraph{The two scans separate at the first restriction.}
In the opening example the four rival densities relative to absence are
$(1+U\epsilon_L,1-U\epsilon_L,1+V\epsilon_R,1-V\epsilon_R)$.
The levels $U,V$ are uniform on $\{1/4,1/2\}$, independent of the two
fair signs. Four auxiliary settings enforce $w_1=w_2$ and $w_3=w_4$
at optimality. Thus $\HH_0$ is spanned by $d=(1,1,-1,-1)$ and
\[
                   d^\top X=\log\frac{1-V^2}{1-U^2}.
\]
Every auxiliary setting is noisy on $d$. Independent levels fail the
first restriction. With $U=V$, only the shared scan survives and its
four means coincide. Now $\W_1$ is the whole simplex, so the noisy
difference $X_1-X_2$ forces the second failure. At the shared scan
allocation $\gamma=0$. The mean completion plan predicts $b+O(e^{-cb})$
by \eqref{eq:fluid}. The actual optimum is $b+\Theta(b^{1/4})$.

With a single experiment, $\W_0$ is the simplex on the closest rivals.
Proposition~\ref{prop:gauss} then gives the familiar Gaussian maximum
\citep{DragalinEtAl2000expansions,FellourisTartakovsky2013discrete}.
In the symmetric setting of \citet[Theorem~4(b)]{LiuSong2026multiple},
$O(B^{1/4+\epsilon/2})$ controls the remainder after the Gaussian term
under their moment conditions. Here the fourth root is the leading excess,
forced by the use of noisy settings during correction.

\paragraph{Lower bounds for the powers.}
Let $M_n=S_n-\sum_{k\le n}\mu_{a_k}$, $w\in\ri\W_0$, and let $N_i$ count
draws outside $\M_i$. At an integrable certificate $\tau$ for $B\one$, the slack
$\Slack=\tau-b+w^\top M_\tau$ satisfies $\Ex(\tau):=1+\E\tau-b=1+\E\Slack$.
For $v\in\W_i$, $b\le v^\top S_\tau\le \tau+v^\top M_\tau+KN_i$.
A relative ball about $w_i\in\ri\W_i$, $w_0=w$, gives
\[
 \Slack+KN_i\ge\max_{v\in\W_i}(w-v)^\top M_\tau
 \ge (w-w_i)^\top M_\tau+c|\Pi_i M_\tau|.
\]
For a bounded-jump martingale $U$ from zero with predictable variance
trace $\Clock$ and integrable $\tau$, we have
$\PP(\Clock_\tau\ge n)\le K\E|U_\tau|/\sqrt n$ for $n\ge1$.
Stop also at radius $\sqrt n$. Jensen bounds the stopped first moment,
so bounded overshoot bounds the second by $K\sqrt n\,\E|U_\tau|$.
Use isometry on misses (Section~\ref{sec:powers}).

Suppose $\E \Slack=o(\sqrt b)$. Then $\tau/b\to1$ in probability by
$\Slack\ge0$ and $\E|M_\tau|^2=O(b)$. The empirical allocation is
asymptotically optimal. If restriction $i+1$ fails, compactness
forces variance at least $cb$ on $\HH_i$ with high probability,
since any optimal allocation of zero such variance would survive.
Applying the stopped estimate to $\Pi_i M$ and using that the linear
term has zero expectation, the displayed maximum has expectation at least $c\sqrt b$.
For $i=0$ this is impossible. For $i=1$ its second moment is $O(b)$,
so $N_1\ge c\sqrt b$ with positive probability. Each such step adds
variance to $\Pi_0 M$. The same stopped bound forces $\E \Slack\gtrsim b^{1/4}$.

\paragraph{Paying only for residual noise.}
Put $L=w^\top S$, $\D_i=(\spn\W_i)^\perp$. By polyhedral duality a small displacement
$d$ is attainable in mean over $\one$ after surplus disposal on
$\M_i$ exactly if $v^\top d\le0$ for all $v\in\W_i$. These are
the active supporting inequalities of
$\operatorname{conv}\{\mu_a:a\in\M_i\}-\R_+^r$ at $\one$.
Thus $d\in\D_i$ takes $O(1+|d|)$ draws tight at $w$
($w^\top\mu_a=1$). These advance $L$ at unit rate. Only the centered
error costs extra.

An optimal mixture leaves $O(\sqrt b)$ expected deficit after
$\lceil b\rceil$ draws. After one success, use the surviving optimum,
discarding its mean surplus, until the remaining gap $b-L$ is a
large multiple of $|S-L\one|$ up to bounded overshoot. This gap
has mean $O(\sqrt b)$ by isometry with a $2b$ time cap. The error
lies in $\D_0$, so correcting it in mean in the remaining budget
costs $O(b^{1/4})$. On a stationary menu replan at half budgets
on that same menu. Residuals stay in its correctable subspace.
The chance of an overlong request is exponentially small in
remaining budget, making the expected completion cost bounded.

\paragraph{Two scalar corrections.}
For dimensions $(1,2,3)$ take $H,z$ to be projections onto
unit directions in $\HH_0$ and $\HH_1\ominus\HH_0$. After removing
$L\one$ and the corresponding components along those directions
adjusted to have zero $w$-mean, write $y$ for the last coordinate
along $\D_1$ (Section~\ref{sec:geometry}). Tight actions removed first add
centered noise to $H$. On the next menu a request in $\D_1$
corrects $y$ while preserving $H$ and adding centered noise to $z$.
Mixing small opposite requests gives a centered wait of positive
$z$ variance, since otherwise both requests survive onto the final
menu with $\D_2=0$. A base of mean $\one$ there fixes $H,z$.
Indeed every action used by a final optimum is tight on a
full-dimensional dual set. Each such action has positive $y$
variance, or it would survive restriction three.

\paragraph{Scalar crossings and the cost per scale.}
A crossing can be cheaper than correcting the entire mean error immediately.
At dyadic remaining gaps $h$, first correct $y$ in mean. From
an input of size $|z|$ wait for a scalar crossing for up to $ch$
draws. On a miss, remove the residual in mean with the full menu.
The expected charge is $O((1+|z|)h^{-1/4})$. Indeed the stopped
variance bound gives miss probability $O((1+|z|)/\sqrt h)$,
centering bounds the first moment on a miss by $|z|+O(1)$, and
Cauchy--Schwarz bounds its square-root moment. On a hit, keep the bounded overshoot for the next block. Since $O(\sqrt h)$ corrective draws inject
$O(h^{1/4})$ noise, each scale costs $O(1)$.

At a relative boundary point $w$ of $\W_1$, a supporting hyperplane through
$w$ contains $\W_0$. The mean criterion supplies a negative $z$
drift preserving $H$ and centered in $y$ after orienting $z$.
Target $u_j h^{1/4}$ in block $j$, where $u_j=16+\min(j,J-j)$
for last block $J$. Targets decrease geometrically. After the first
block the centered wait is needed only for a shortfall. The fourth
moment of injected noise is $O(h)$, so the cost per block is
$O(h^{-1/4}+u_j^{-3})$. If $w\in\ri\W_1$ lies on the boundary of
$\W_2$, we can decrease $y$ without disturbing $H,z$. Target
$u_j\sqrt h$ in $y$. Only an exponentially rare deviation in $u_j^2$
requires a noisy correction after the first block. Both costs sum
to a constant. Section~\ref{sec:schedule} bounds the cost on interrupted paths.

\paragraph{The logarithmic lower bound in the interior.}
Now $w$ is interior to all three sets in their affine hulls.
Call an action tight if $w^\top\mu_a=1$. Within the tight actions,
call the three successive classes $\M_0\setminus\M_1$,
$\M_1\setminus\M_2$ and $\M_2$ transfers, repairs and bases.
Repairs have centered noisy $z$ increments, and bases
have centered noisy $y$ increments. For large $h=b-L$ use
\[
 \begin{gathered}
 Q(s,t)=\max_{|v|\le1}\{vs+(1-v^2)t/2\},\qquad
 \rho=\alpha(h+\lambda y^2)^{1/4},\\
 x=Q(z,\rho),\qquad g=\int_0^x(h+t^2/\Lambda)^{-1/4}\,dt .
 \end{gathered}
\]
The width $\rho$ has the size of the $z$ fluctuation produced by a
typical $y$ correction. Near $z=0$, $x$ is at least $\rho/2$, so even
there $-g_h$ is at least of order $1/h$.
For large $x$, the integral softens the growth to $O_\Lambda(\sqrt x)$,
the cost of correcting $z$ by transfers.

A centered noisy jump of $s$ earns $c/t$ at frozen width when
$|s|<t$ by its inward second moment. Otherwise use Jensen on $|s|$.
Since $|\Delta\rho|\le K\alpha^2/\rho$, small $\alpha$ gives
$\E\Delta x\ge0$ on repairs. As $|g_{xx}|\le 2(-g_h)/\Lambda$,
large $\Lambda$ leaves a gain of order $-g_h\gtrsim1/h$. On bases
the change of $\rho$ can cancel only a fraction of this gain.
For $q=\lambda\,\mathrm{Var}(\Delta y)\in(0,1]$ and $s=\lambda y^2/(h+\lambda y^2)$ the leading fraction left is
\[
 s+q(1-s)(1-3s/2)=(1-q)s+q\big[5/8+3(s-1/2)^2/2\big]\ge5q/8 .
\]
To handle transfers changing $H$, choose $\ell=c_\Lambda h^{1/4}$ so
$\ell_h=-\lim_{x\to\infty}g_h(h,x)$. Put $u=\epsilon(\ell+g)$ and
$V=Q(H,u)-\epsilon\ell/2$. For $H$ fixed, $0\le Q_t\le1/2$ splits the drift between the
gain of $g$ and the decrease of $\ell$. The cancellation gives
$u|\Delta u|\le K_\Lambda\epsilon^2$, so the same frozen inequality pays
for the moving width. Every tight draw earns at least $c/h$.
Stop when $h$ first falls below a large constant. Since $\W_2$ has full dimension, $w>0$. Writing $I$ for the number of
nontight draws, the certificate gives
\[
 \E\tau-b=\E(L_\tau-b)+\E\sum_{t\le\tau}(1-w^\top\mu_{a_t})
         \ \ge\ c\,\E(|H_\tau|+|z_\tau|+|y_\tau|+I).
\]
Unit drift up to these losses bounds the expected time from this crossing
to certification by $O(1+\E\tau-b)$. Thus stopped
$V$ and nontight losses cost
$O(1+\E\tau-b)$. Summing until $h$ is bounded forces $\Omega(\log b)$.

\section{Six hypotheses admit a continuum of powers}\label{sec:six}
A scalar error can cross zero in a single step. In a plane, crossing
one axis can leave the error on the other axis large. The learner
can now benefit from choosing which coordinate gets more variance.

\begin{theorem}\label{thm:main}
Fix $0<\xi_0<1/8$. There is a family of seven-experiment menus
with one common KL table realizing every $\xi\in[\xi_0,1/8]$. At
each experiment the five marginal laws of $X^a$ and the range of
$\Cov_0 X^a$ stay fixed. For both $V=V_0,V_{\max}$,
\[
                         V(B)-B/C=\Theta(B^\xi).
\]
Two of the experiments agree even with each other on these summaries.
Deleting either gives order $\Theta(B^{1/8})$ with the same
$C$. Preassigning the sequence of choices between them has the same
cost, even with adaptive timing and stopping.
\end{theorem}

Call the two experiments \emph{repairs}. The learner can decide when to
repair, which other experiments to use and when to stop. Only the order
of repairs is fixed. Each repair consumes the next entry of an infinite
list chosen before sampling, possibly using $B$ and private randomness.
Let $V_{\mathrm{list}}(B)$ denote the optimal target cost under this restriction.
For $\xi<1/8$ the theorem gives
\[
 \frac{V_{\mathrm{list}}(B)}{V_0(B)}\longrightarrow1,
 \qquad
 \frac{V_{\mathrm{list}}(B)-b}{V_0(B)-b}=\Theta(B^{1/8-\xi})\longrightarrow\infty.
\]
We outline the construction and the two bounds below. Appendix~\ref{app:six}
gives the full proof, including the preassigned case in Section~\ref{sec:list}.

\paragraph{A variance split invisible to KL.}
Specify the five scores $X$ under hypothesis $0$ with $\E e^{-X_j}=1$.
Tilting by $e^{-X_j}$ then defines rival $j$.
Put $q_1=(1,1,-1)$, $q_2=(1,-1,1)$ and $\widetilde v=(v_1,v_1,v_2,v_3)$.
Both repairs use
\[
           X_{1:4}=(\log\cosh T)\one+T\zeta\,\widetilde q_I
\]
with a fair sign $\zeta$ independent of $(T,I)$. Let $T$ take values $1,t$ ($t>1$) with probabilities $\omega,1-\omega$,
where $\omega\tanh1=(1-\omega)t\tanh t$. The index $I\in\{1,2\}$ selects a column.
In the first repair, $\PP(I=1\mid T=1)=1-z$ and
$\PP(I=1\mid T=t)=z$, with $1/2\le z<1$. The second repair swaps
the columns. The last score is independent of the first four
with fixed mean $C+1/4$, $C=\E\log\cosh T$. For $1\le j,k\le4$,
\[
 D_{\mathrm{KL}}(P_j\Vert P_k)=\E[T\tanh T(1-\widetilde q_{I,j}\widetilde q_{I,k})].
\]
Both columns receive KL weight $\omega\tanh 1$, while variances use $T^2$.
Independence and the marginals fix the other KL entries.
The support and hence the covariance range stay fixed.

\paragraph{The error that a repair creates.}
From the normalized scores $S$ form $\barS=((S_1+S_2)/2,S_3,S_4)$,
its average $L=\one^\top\barS/3$, the gap $H=S_1-S_2$ and the lead $Y=S_5-L$.
Let $Z$ give the coordinates of $\barS-L\one$ in the basis $q_i-\one/3$.
Each repair adds $(T/C)\zeta e_I$ to $Z$. All seven experiments give
unit mean progress in $L$ and positive variance in $Y$.
\[
\begin{array}{@{}llll@{}}
\toprule
 &\Delta H&\Delta Z&\E\Delta Y\\
\midrule
\text{One base}&0&0&0\\
\text{Four transfers}&\text{centered with positive variance}
 &\text{means positively span }\R^2&0\\
\text{Two repairs}&0&\text{centered with swapped variances}&1/(4C)\\
\bottomrule
\end{array}
\]
The base copies one score on the first four entries. Transfers have
first four unnormalized means $\widetilde v$ for
$v=C\one\pm(C/3)(e_i-e_3)$, $i=1,2$. Independent Bernoulli bits
realize these means and make zero uniquely hardest. Both the base
and transfers have fifth mean $C$. Thus $C$ is the optimal rate.

\paragraph{The first planar correction.}
The repair drift forces $w_5=0$ and the opposite transfer means force
$w_1+w_2=w_3=w_4=1/3$. Thus $\HH_0$ is the line for $H$. Removing
transfers leaves just $w_5=0$ on the simplex, so $\dim\HH_1=3$.
Removing repairs leaves the base and $\HH_2=\one^\perp$.
The base is noisy in $Y$, so the third restriction fails. The jump from one to three replaces the scalar
$z$ of Section~\ref{sec:five} by a plane. A path can cross either axis
while missing a disk about the origin.

\begin{figure}[htb]
\centering\includegraphics[width=.99\linewidth]{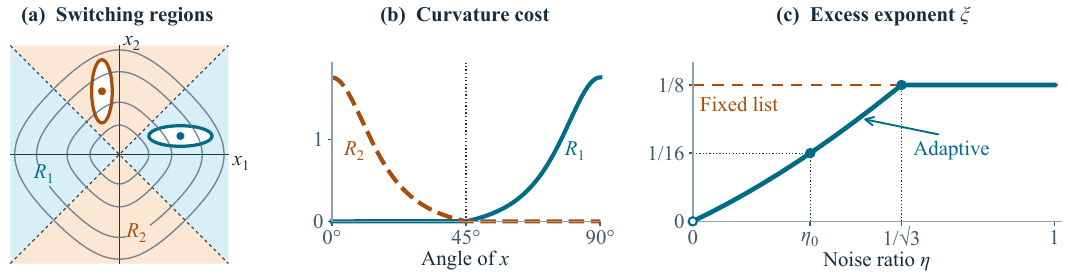}
\caption{Adaptive choice between two repairs. At $\eta_0=\tan(\pi/10)$,
$p=3/4$. (a) The shaded regions indicate the selected repair. The curves
show levels of $\Phi$ and the ellipses show the repair covariances up to scale.
(b) On the unit quarter-circle the minimum of $\tr(\Gamma_jD^2\Phi)$
is zero and the minimizer switches at $45^\circ$ (maximum variance one).
(c) At $\eta_0$ adaptive choice reduces the excess exponent from $1/8$ to
$1/16$. The open circle marks the limit as $\eta\downarrow0$.}
\label{fig:switch}
\end{figure}
\paragraph{A switching law.}
Consider first a run of repairs alone. Starting between two circles,
how likely is the error to reach the outer circle before returning to
the inner one? For controlled diffusions, homogeneous solutions give
bounds on this probability \citep[Section~6]{ASS2011}. We construct
such a function explicitly and adjust it for the discrete jumps.
In construction order, repairs $R_1,R_2$ have planar covariances proportional
to $\diag(1,\eta^2)$ and its swap. The noise ratio satisfies
$\eta^2=(1-\lambda)/\lambda$ with $\lambda=(\omega(1-z)+(1-\omega)t^2z)/(\omega+(1-\omega)t^2)$.
Set $\eta_*=\min(\eta,1/\sqrt3)$. For $u=\max_i|x_i|$, $v=\min_i|x_i|$, put
\[
 \Phi(x)=\Re (u+\mathrm i v/\eta_*)^p,\qquad
 p=1-\frac{\arctan \eta_*}{\arctan(1/\eta_*)},\qquad \xi=\frac{1-p}{4}.
\]
In $x_1>x_2>0$, $\Phi_{11}+\eta_*^2\Phi_{22}=0$ and $\Phi_{11}\le0$,
since $(2-p)\arctan(1/\eta_*)=\pi/2$. Let $\Gamma_j$ denote the
planar covariance of repair $j$. Placing the larger variance along
the larger absolute coordinate minimizes $\tr(\Gamma_jD^2\Phi)$.
The minimum is nonnegative, with equality off the origin for $\eta\le1/\sqrt3$.

To see where the exponent comes from, fold the plane by symmetry
and use polar coordinates in $(u,v/\eta_*)$. The resulting wedge has
angle $\theta_0=\arctan(1/\eta_*)$. Its lower edge is a symmetry axis,
so the harmonic profile takes the form $R^p\cos(p\theta)$
\citep{VW1985,daCosta2025}. At the upper edge $u=v$, exchanging the
coordinates must leave the gradient unchanged in the original plane.
Equating the two derivatives gives $\tan((1-p)\theta_0)=\eta_*$,
which determines $p$. Both pure second derivatives vanish there,
and the Hessian is Lipschitz on annuli.

For bounded jumps, the Taylor error is $O(R^{p-3})$ at $R=|x|\gg1$. Since
$x\cdot\nabla\Phi=p\Phi$ and the covariances are positive definite,
$\E[(\Delta\Phi)^2]\gtrsim R^{2p-2}$. Adding or subtracting
$\log(1+\Phi)$ provides signed curvature of order $R^{-2}$, dominating
the error. Thus for $p>1/2$, $\Phi+\log(1+\Phi)$ is supermean outside a ball
under the switching rule. For all $p\in[1/2,1)$, $F_-=(\Phi-\log(1+\Phi)-K_0)_+$ is submean
everywhere for both repairs if $K_0$ is large.

\paragraph{The exponent from two spatial scales.}
From a typical radius $h^{1/4}$, a wait of order $h$ explores radii of order
$h^{1/2}$. Preserving a $p$-moment permits mass of order $h^{-p/4}$ there.
Transfers at that scale cost $h^{1/4}$ in noise, giving $h^{(1-p)/4}$ in
expectation. Controlled localization \citep{GurelGurevichEtAl2014localization,AZ2016}
measures concentration at a prescribed time. Here the learner chooses when
to stop and pays the square root of the residual on a miss.

\paragraph{Upper bound.}
With $h$ remaining in common progress, correcting the lead takes
$O(\sqrt h)$ draws in expectation and produces input $x$ with
$\E|x|^p=O(h^{p/4})$. Run the switching rule to the ball or a
deadline $n\asymp h$, discarding excess mean lead. At $p=1/2$ skip this wait and correct directly. For $p>1/2$ its stopped
$p$-moment is $O(1+|x|^p)$. Stopping also at radius $\sqrt n$
and using isometry gives miss probability $O((1+|x|^p)n^{-p/2})$.
H\"older on a miss bounds the expected square root of the residual by
$O(1+(1+|x|^p)n^{(1/2-p)/2})$. This pays for the centered error
of removing that residual in mean by transfers. The resulting
$O(h^\xi)$ costs sum geometrically over halving levels.

\paragraph{Lower bound.}
Put $\scaleB=\sqrt b$. Suppose a certificate $\tau$ satisfies $\Ex=\Ex(\tau)
=o(b^{(1-p)/4})$. Then $\E(|H_\tau|+|Z_\tau|+(Y_\tau)_-)=O(\Ex)$.
Stopping $H$ at $\sqrt m$ bounds the transfer count tail by
$O(\Ex/\sqrt m)$. The lead minus its drift has variance $\gtrsim b$ and fourth moment $O(b^2)$
at a deterministic time $cb$ preceding certification. Its absolute first
moment there is $\gtrsim \scaleB$ by interpolation and can only increase
in expectation up to $\tau$. Centering and the stopped second moment
$O(b)$ force a negative fluctuation of size $c\scaleB$ with positive probability.
Since $\E(Y_\tau)_-=O(\Ex)$, this requires order $\scaleB$ repairs. Isometry forces a
planar excursion of order $\sqrt{\scaleB}$, since transfers contribute
$o_{\mathbb P}(\sqrt{\scaleB})$. Up to a large cutoff $|Z|\le K'\scaleB$ use
\[
 \rho=\rho(Z)=\rho_0+\epsilon \scaleB^{1/2-p}F_-(Z),\qquad
 Q=\max_{|v|\le1}\{vH+(1-v^2)\rho/2\}.
\]
The factor $\scaleB^{1/2-p}$ makes the width of order $\sqrt{\scaleB}$ at
radius $\scaleB$ and of order $b^{(1-p)/4}$ at the forced visit.
Repairs are submean. For $|H|<\rho$, transfer variance earns $c/\rho$
at frozen width, covering the change since $\rho|\Delta \rho|=O(\epsilon)$.
Outside use Jensen on $|H|$. The probability that either the spatial cutoff or the time cap $2b$
interrupts the certificate is $O(\Ex/\sqrt{\scaleB})$
by the transfer tail and a conditional second moment estimate.
Indeed, following a spatial exit, a repair sum of size $K'\scaleB/3$ by time
$2b$ has conditional probability at most $K/(K')^2$. A return otherwise
requires many transfers, a large terminal error or a late stop.
On the excursion $Q\ge \rho/2\gtrsim b^{(1-p)/4}$. Since early widths are
$O(\sqrt{\scaleB})$ and terminal widths are $O(1+|Z_\tau|)$, optional sampling
forces an expected value of at least $c b^{(1-p)/4}$ at the capped stop, contradicting the $O(\Ex)$ bound there.

Finally $\eta=\tan(2\pi\xi/(1+4\xi))$ is attainable for the entire
interval at a single large $t$ since $(1-\omega)t^2/\omega\to\infty$.
With just one repair, whitening and the lower profile at $\eta_*=1/\sqrt3$
give $1/8$, attained without waiting.

\paragraph{Adaptive timing cannot replace adaptive choice.}
With a preassigned list the planar sum $U_j$ of the first $j$ repair jumps
is a walk with independent increments conditional on that list. Its terminal
index $J$ is still chosen adaptively. The transfer bound gives
$\PP(|U_J|\ge R)\le K\Ex/\sqrt R$ for $R\ge1$. For large dyadic $m$,
a fresh list walk from any point hits the disk of radius $s\sqrt m$
during steps $[m/2,3m/2]$ with probability at most $\theta$, where $\theta$
can be arbitrarily small by choosing $s$ small. In fact the expected
number of visits to the doubled disk from step $m/2$ to
step $3m$ is $O(ms^2)$. After a hit, each of order $\log(1/s)$ dyadic
lag bands contributes $\Omega(ms^2)$ expected visits by the central limit
theorem, uniformly over lists (Section~\ref{sec:list}).

Apply this uniform estimate to the fresh walk after reaching repair $m/2$.
Splitting $u_m=\PP(J\ge m)$ according to whether $J\ge2m$, the terminal
position is large, or a small disk is hit, gives
\[
 u_m\le u_{2m}+K_s \Ex m^{-1/4}+\theta u_{m/2}.
\]
The supremum of $m^{1/4}u_m$ is finite by integrability of $J$.
Since $2^{-1/4}+\theta 2^{1/4}<1$ for small $\theta$, taking a dyadic
supremum gives $m^{1/4}u_m\le K\Ex$. The forced repair count at $m$
of order $\sqrt b$ now requires $\Ex\gtrsim b^{1/8}$.

\paragraph{Minimax cost.}
Every nonzero truth can certify with one fixed transfer at rate above
$C$. A pilot of $O(\log B)=o(B^\xi)$ transfer draws selects the true
candidate with error at most $B^{-4}$. Neither the pilot nor the restart
uses a repair (Section~\ref{sec:test}).

\section{Joint moments control the cost of every deficit}\label{sec:moment}
The value of a repair depends on the deficit when it is chosen.
To decide whether we can discard it in advance, we compare the optimal
costs of covering \emph{every} deficit. Return to raw log likelihood units.
Write $V_{0,\nu}$ for the target testing cost with menu $\nu$.
For $j=2,3,4$ let $T_j(\nu_a)=(\E_{\nu_a}X^{\otimes d})_{d=1}^j$
collect the raw joint moments and put $T_j(\nu)=\{T_j(\nu_a):a\in\M\}$.
Set $f_2(t)=t^{1/3}$, $f_3(t)=\log t$, $f_4(t)=1$.

\begin{theorem}[Uniform comparison]\label{th:joint}
Suppose menus $\nu,\nup$ have corresponding labels and
$T_j(\nu_a)=T_j(\nup_a)$ for every label. Then for every $x\in\R^r$,
\[
             |U_\nu(x)-U_{\nup}(x)|\le K f_j(2+|x|).
\]
In particular the optimal expected test durations at the target differ by
$O(1)$ under fourth-order matching, with no rank condition.
\end{theorem}

\begin{corollary}[Moment hulls]\label{cor:hull}
If $\operatorname{conv} T_j(\nu)\subseteq\operatorname{conv} T_j(\nup)$,
where the hull runs over actions, then
$U_{\nup}(x)\le U_\nu(x)+K f_j(2+|x|)$ and
$V_{0,\nup}(B)\le V_{0,\nu}(B)+K f_j(2+B)$.
In particular, deleting actions whose fourth-order vectors lie in the
retained hull gives $0\le V_{0,\mathrm{kept}}(B)-V_0(B)\le K$.
\end{corollary}
\begin{proof}
Represent each source vector by one distribution over destination
actions, common to all degrees. Draw from this distribution afresh and
include the action identity in the observation. Its probability cancels
in every likelihood ratio. Thus the resulting virtual action has exactly
the required moments. The destination can implement the virtual menu
at unit cost. Distinguishability passes to that menu since
$\E_0(X_i-X_j)^2$ detects equality of the two laws, with $X_0=0$.
Apply Theorem~\ref{th:joint} and \eqref{eq:bridge}. For deletion,
the opposite inequality follows by inclusion. Equal hulls preserve $C$
by projection onto the means.
\end{proof}

Keep one action per vertex of the fourth-order hull. By Carath\'eodory's
theorem, at most $\binom{r+4}{4}$ retained actions witness each deletion.

\paragraph{A match that requires mixing.}
On five signs $s_i\in\{-1,1\}$ let the two retained laws at zero
have densities $1\pm\varepsilon s_1s_2$ relative to uniform, $0<\varepsilon<1$.
Give a third action density $1+\varepsilon\prod_{i=1}^5s_i$.
In each case set $X_i=\log\cosh(1)+s_i$. Fair marginals give
$\E_0 e^{-X_i}=1$, so tilting defines the five rivals. Neither retained
action matches the third even at degree two. Their equal mixture is
uniform and matches every polynomial through degree four by sign
orthogonality. No mixture matches the fifth sign product. The deletion
guarantee continues to hold with any additional fixed actions.

\begin{proof}[Proof of Theorem~\ref{th:joint} for degree four]
Write $\zeta f(x)=\int f(x-z)\,\zeta(dz)$, products for convolution and $I=\delta_0$.
With $U=U_\nu$, one extra draw gives a nonnegative Bellman slack
\begin{equation}\label{eq:slack}
                      0\le g_a=1+\nu_a U-U\le K.
\end{equation}
The upper bound follows from bounded increments and subadditivity.
Section~\ref{sec:fourier} justifies measurability and the recursion.

\paragraph{One kernel for all actions.}\label{proof:kernel}
Lindeberg replacement controls smooth functionals by adding local errors
\citep{Chatterjee2006}. Here $U$ can jump and the number of replacements
is itself a stopping time. Even a uniform one-step error $\epsilon$
could cost $\epsilon\,\E\tau$ after summation. Instead, we will pay for
smoothing only at the two ends of the path.

We construct a probability kernel $\Kern_*$ with
finite first moment so that $F=\Kern_*U$ satisfies $1+\nup_aF-F\ge0$ for
\emph{every} label. A common $F$ lets the inequalities telescope even
when the learner switches actions at every step. To preserve their sign,
we factor the signed error $R_a=\nup_a-\nu_a$ through $I-\nu_a$ and apply
the resulting correction to the nonnegative slack $g_a$.

\paragraph{Factoring the change of law.}
For a single action, imagine solving $D_a(I-\nu_a)=R_a$.
The formal solution is a sum of $R_a\nu_a^n$ over $n\ge0$.
Two issues have to be resolved. For lattice laws the individual
terms can stay large in total variation, so we first smooth the
series. Even after smoothing, $I-D_a$ may be signed. We will use a
second convolution to obtain positivity for all actions at once.

Choose a nonnegative Schwartz probability density $\phi$ with smooth
compactly supported Fourier transform by normalizing the squared modulus
of the inverse transform of a smooth nonzero bump. Take a real Schwartz
function $\theta$ whose smooth compactly supported transform equals one on
the support of $\widehat\phi$ (use an even cutoff). Dilation to scale $\Lambda$
gives $\phi_\Lambda\theta_\Lambda=\phi_\Lambda$. The cutoff $\theta$ may have either sign.
For $k=j+1\in\{3,4,5\}$, matching through $j$, $\psi=\phi,\theta$, large $\Lambda$
and $s=\sqrt{\Lambda^2+n}$, Section~\ref{sec:fourier} proves
\begin{equation}\label{eq:smooth}
 \int\left(1+\frac{|z-(n+1)m_a|}{s}\right)^2
       |\,\psi_\Lambda R_a \nu_a^n\,|(dz)\le K s^{-k}.
\end{equation}
The moment cancellations supply the power. Only the covariance range
needs diffusive scaling, so singular and lattice laws are allowed.

\paragraph{Summability at degree four.}
With $k=5$ set
\[
 D_a=\sum_{n\ge0}\theta_\Lambda R_a \nu_a^n,\qquad
 D=\sum_a |D_a|,\qquad d=D(\R^r).
\]
Here $|D_a|$ denotes total variation measure. The $n$th summand has
first absolute moment at most $K(1+n+s)s^{-5}=O_\Lambda((1+n)^{-3/2})$.
The factor $n$ pays for the moving center. This is where the fourth
moment enters. Matching only three degrees would give the borderline
bound $O_\Lambda((1+n)^{-1})$ by the same argument.
At degree four the series converges with a finite first moment, and telescoping gives
$D_a(I-\nu_a)=\theta_\Lambda R_a$. Also $d\le K\sum_{n\ge0}(\Lambda^2+n)^{-5/2}
=O(\Lambda^{-3})$. Fix $\Lambda$ with $d\le1/2$.

\paragraph{Positivity for all actions.}
We use the geometric series from convolution quotient theory
\citep{RS1983,Mattner1999}, with $D$ dominating all $D_a$ at once.
Put $W=(1-d)\sum_{i\ge0}D^i$ and $\Kern_*=W\phi_\Lambda$. Both are probabilities
with finite first moments since $\int |z|W(dz)\le(1-d)^{-1}\int |z|D(dz)$.
The key identity is
\begin{equation}\label{eq:positive}
 W(I-D_a)=(1-d)I+W(D-D_a)\ge0.
\end{equation}
Now $\Kern_*\theta_\Lambda=\Kern_*$ and $D_a$ has zero mass. For $F=\Kern_*U$ this gives
\begin{equation}\label{eq:transfer}
 1+\nup_aF-F
 =\Kern_*g_a+\Kern_*D_a(I-\nu_a)U
 =\Kern_*(I-D_a)g_a\ge0,
\end{equation}
since $(I-\nu_a)U=1-g_a$. All products are justified by linear growth
and the finite first moments.

By subadditivity $|F-U|\le K$ uniformly. Along an integrable $\nup$-certificate
with residual $x_t$, sum \eqref{eq:transfer} to $\tau\wedge m$ and pass to
the limit using $F(x_{\tau\wedge m})\le K(1+|x|+\tau)$.
Since $U(x_\tau)=0$, we have $F(x_\tau)\le K$ and
$U_\nu(x)\le F(x)+K\le\E\tau+O(1)$. Take the infimum and reverse the menus.
Section~\ref{sec:truncation} proves the other degrees by truncation.
\end{proof}

Section~\ref{mc5} weakens the matching requirement for order comparison.
Actions with a strict dual loss or with noise along an initial dual
contrast need only match through degree two.

\section{Consequences for experiment selection}
In fixed-confidence pure exploration, an optimal allocation specifies
sampling proportions. Restricting the learner to its support can raise
the excess order. For instance, retaining only the shared scan removes
every way to direct effort toward the sign with less evidence. At six hypotheses, even with both repairs available,
choosing their order in advance can increase the excess by a diverging factor.

\citet[Theorem~1]{LinEtAl2026elimination} study the cost of eliminating
hypotheses during sampling. Corollary~\ref{cor:hull} gives a criterion for
eliminating experiments before sampling. It compares optimal costs on
the two menus, allowing the learner to redesign its policy.

The deletion criterion also applies after observations have been
collected. If the remaining raw deficit is $x$, Corollary~\ref{cor:hull}
bounds the change in the optimal certificate cost by the same constant
for every $x$. This uniformity comes from transferring the Bellman
inequality exactly in \eqref{eq:transfer}. Section~\ref{sec:comparisonliterature}
compares the argument with moment coupling for discounted control
\citep{ZG2024}.

\paragraph{Open questions.}
For the planar model, full covariances determine the exponent when the
covariance cone has at most two extreme rays (Corollary~\ref{cor:cone}). The eighth-root regime ends when
the ratio of the two generalized eigenvalues exceeds nine. Whether means and
full covariances determine the excess order in general remains open.
At six hypotheses Section~\ref{sec:finite} reduces any counterexample
to changing at most 21 masses in a single experiment. For additive
precision it remains open whether matching through degree three suffices.
The logarithm in our bound comes from paying for the moving center
in absolute value.

\label{main:end}
\pdfbookmark[1]{AI use statement}{aiuse}
\section*{AI use statement}
The authors used OpenAI Codex in the research and preparation of this paper. The investigation was guided by the authors’ observation that correcting residual evidence imbalances can force the use of experiments that reintroduce fluctuations suppressed by a first-order optimal allocation. The authors pursued the implications of this mechanism for the limits of KL sufficiency, the possible spectrum of excess exponents, and the distributional information required for bounded-cost experiment substitution.

The mathematical constructions and proofs were developed through repeated interaction between the authors and Codex. Both contributed mathematical ideas and arguments, including the construction of KL-equivalent experiments, the analysis of controlled fluctuations, and the development of uniform comparison bounds. Codex proposed several key proof strategies and assisted in examining intermediate arguments and counterexamples.

Codex also assisted with computational checks, literature searches, figures, writing, and editing. The authors checked the mathematical arguments and take full responsibility for the contents of the paper.
\providecommand{\doi}[1]{doi\space\href{https://doi.org/#1}{\begingroup\urlstyle{rm}\nolinkurl{#1}\endgroup}}
\pdfbookmark[1]{References}{references}
\bibliography{references}
\clearpage
\appendix
\pdfbookmark[1]{Proof guide and notation}{proofguide}
\section*{Proof guide and notation}\label{guide:proofs}
Equation~\eqref{eq:bridge} reduces testing to covering an evidence deficit.
At the target, the two optimal expected durations differ by $O(1)$.
Theorems~\ref{th:five} and~\ref{thm:main} bound the cost for $B\one$.
Theorem~\ref{th:joint} compares menus at every deficit, including those
reached after an adaptive choice.

\medskip
\noindent\textbf{Where to enter the proofs}\par
\smallskip
\noindent\begin{tabular*}{\linewidth}{@{\extracolsep{\fill}}llr@{}}
\toprule
Claim & Key step & Page\\
\midrule
\hyperref[eq:bridge]{Testing and certificates} & Complete a test at bounded expected cost & \pageref{eq:bridge}\\
\hyperref[prop:gauss]{Gaussian correction} & Replace adaptive counts under uniqueness & \pageref{sec:gproof}\\
\hyperref[th:five]{Square and fourth roots} & Force draws outside a restricted menu & \pageref{sec:powers}\\
\hyperref[sec:geometry]{Scalar corrections} & Choose a drift or wait for a crossing & \pageref{sec:schedule}\\
\hyperref[sec:price]{Logarithmic lower bound} & Accumulate drift over remaining budgets & \pageref{sec:price}\\
\hyperref[sec:tests]{KL through four hypotheses} & Recover silent contrasts from KL zeros & \pageref{proof:four}\\
\hyperref[sec:examples]{Five hypotheses} & Compare shared and independent scans & \pageref{sec:examples}\\
\midrule
\hyperref[thm:main]{Six hypotheses} & Vary the covariance while fixing every KL entry & \pageref{sec:family}\\
\hyperref[lem:jump]{Planar switching} & Control the Taylor error of the profile & \pageref{sec:plane}\\
\hyperref[eq:visit]{Adaptive lower bound} & Bound the cost of a forced planar excursion & \pageref{sec:lower}\\
\hyperref[sec:upper]{Adaptive upper bound} & Pay for the residual on a missed return & \pageref{sec:upper}\\
\hyperref[cor:cone]{Two covariance rays} & Reduce the pair to swapped diagonal matrices & \pageref{sec:cone}\\
\hyperref[sec:list]{Preassigned sequence} & Bound disk hits uniformly over list suffixes & \pageref{sec:list}\\
\midrule
\hyperref[th:joint]{Fourth moments} & Preserve all Bellman inequalities with one kernel & \pageref{proof:kernel}\\
\hyperref[eq:smooth]{Singular covariance} & Rescale only the noisy directions diffusively & \pageref{sec:fourier}\\
\hyperref[th:joint]{Degrees two and three} & Truncate the correction and bound its tail & \pageref{sec:truncation}\\
\hyperref[mc5]{Restricted matching} & Couple blocks on infrequently used labels & \pageref{mc5}\\
\hyperref[sec:neighbours]{Earlier bounds} & Compare the available correction actions & \pageref{sec:neighbours}\\
\bottomrule
\end{tabular*}

\medskip
\noindent\textbf{Evidence and cost}\par
\smallskip
\noindent\begin{tabular}{@{}l@{\qquad}l@{}}
$\delta,\ B=\log(1/\delta)$ & Error tolerance and raw evidence threshold\\
$C=C_0,\ b=B/C$ & Target information rate and first-order sample size\\
$r,\ \M,\ \pi$ & Number of rivals, experiment menu and allocation on that menu\\
$P_i^a,\ \nu_a$ & Observation law under $i$ and law of the raw score $X^a$ under truth $0$\\
$V_i(B),\ V_{\max}(B)$ & Optimal expected duration at $i$ and minimax duration\\
$U_\nu(x)$ & Optimal expected draws to cover the raw deficit $x$ under truth $0$\\
$\Ex_B,\ \Ex(\tau)$ & $1+(V_0(B)-b)_+$ for tests and $1+\E_0\tau-b$ for a certificate\\
$\mu_a,\ \Sigma_a,\ E_a$ & Mean, covariance and covariance range of $X^a/C$ under truth $0$\\
$M_n,\ \Slack$ & Centered normalized evidence and slack $\tau-b+w^\top M_\tau$\\
$A,\ \mathcal P,\ G_\pi$ & Matrix of columns $\mu_a$, optimal allocations and Gaussian fluctuation\\
$\M_i,\ \W_i$ & Menu and optimal dual weights after $i$ successful restrictions\\
$\HH_i,\ \Pi_i,\ \D_i$ & Dual contrast space, its projector and $(\spn\W_i)^\perp$\\
\end{tabular}

\paragraph{The two control arguments.}
In both proofs $S$ is normalized evidence, $L$ measures common progress,
and $H$ is the scalar error created by transfers. In Appendix~\ref{app:five},
a correction of $y$ can disturb the scalar $z$. Compare the schedule in
Section~\ref{sec:schedule} with its lower bound in Section~\ref{sec:price}.
In Appendix~\ref{app:six}, repairing the lead $Y=S_5-L$ disturbs the plane
$Z$. The noise ratio $\eta$ fixes the degree $p$ of $\Phi$ and hence
$\xi=(1-p)/4$ by \eqref{eq:power}.

\smallskip
\noindent\emph{Select a claim or page number to follow a link. Select the page number in the footer to return.}
\clearpage

\section{Smoothing and a refinement of the comparison}\label{app:comparison}
\subsection{Bellman slack and the weighted estimate}\label{sec:fourier}
\begin{proof}[Proof of \eqref{eq:slack}]
Write $U=U_\nu$. Set the fallback time to zero at $x\le0$. Else
use the fixed cycle, checking for completion after each cycle.
Its expected time is Borel by
summing its tail. Iterate the minimum of fallback and one action followed
by the preceding value. At a nonpositive residual the fallback
already gives zero. Finite minima have Borel selectors. Conditional
freshness gives the recursion even for full-history policies. The values
decrease to $U$. Indeed, first shorten any integrable certificate to the
first feasible stop. With fallback value $U^{(0)}$ the iteration is
\[
 U^{(n+1)}=\min\{U^{(0)},\min_a(1+\nu_a U^{(n)})\}.
\]
The truncated rule can always choose fallback earlier. Forcing fallback
at $n$ on a still unfinished path costs at most
$K(1+|x|+n)\PP(\tau>n)=o(1)$ in expectation, since
$n\PP(\tau>n)\le\E[\tau\one_{\{\tau>n\}}]$. Each iterate is attainable.
For each fixed $x$, $U^{(0)}(x-X^a)$ is bounded by the cycle estimate,
so dominated convergence gives $U\le1+\nu_aU$ separately for each $a$.
Subadditivity gives the uniform upper bound on the slack. This argument
also supplies policies using only the evidence and actions at the target.
\end{proof}

\begin{proof}[Proof of \eqref{eq:smooth}]
Here $k=j+1\in\{3,4,5\}$ and $\psi_\Lambda(z)=\Lambda^{-r}\psi(z/\Lambda)$. In particular the two means and
covariances match. Fix a label, suppress the index and set $m=m_a$. The common covariance
has range $E$. Both centered laws are supported on $E$ since all contrasts
in $E^\perp$ have zero variance. If $E=0$ then $R=0$. Write $R^0$ for
the translation of $R$ by $-m$. Its moments through degree $k-1$ vanish.
We prove \eqref{eq:smooth} also with $\nu^n$ replaced by $\nu^i \nup^{n-i}$.

Let $s=(\Lambda^2+n)^{1/2}$ and let $\Pi$ be orthogonal projection onto $E$.
Push the signed measure $\zeta=\psi_\Lambda R \nu^i \nup^{n-i}$ forward by
\[
 z\longmapsto y=\left(\frac{\Pi(z-(n+1)m)}s,\,
                 \frac{(I_r-\Pi)(z-(n+1)m)}\Lambda\right)\in E\oplus E^\perp ,
\]
where $I_r$ is the identity matrix. Translation removes all $n+1$
mean factors, including the one from $R$. In orthonormal coordinates
on the two subspaces the transform of this pushforward is
\[
 \widehat\psi(\Lambda u/s,v)\widehat{R^0}(u/s)
             \chi_\nu(u/s)^i\chi_{\nup}(u/s)^{n-i},
\]
where the $\chi$'s are centered characteristic functions on $E$.
On the support, $|u/s|\le K/\Lambda$, $|v|\le K$. For large $\Lambda$ both
characteristic functions have smooth logs there and modulus at most
$\exp(-c|u/s|^2)$ by positive definiteness on $E$. Each fixed derivative
of order $l<k$ in $u$ of $\widehat{R^0}(u/s)$ is bounded by
$K_l s^{-l}|u/s|^{k-l}$ by the vanishing moments. For $l\ge k$
the chain rule gives $K_l s^{-l}$. Both bounds are at most
$K_l s^{-k}(1+|u|)^k$.
Use the local logarithms taking value zero at zero. With $i$ the
number of $\nu$ factors, put $\mathfrak{h}=i\log\chi_\nu(u/s)+(n-i)\log\chi_{\nup}(u/s)$.
Centering gives
$|\nabla \mathfrak{h}|\le K n|u|/s^2$. For $l\ge2$,
$|\nabla^l \mathfrak{h}|\le K_l n/s^l\le K_l$. Differentiating $\exp \mathfrak{h}$ thus
costs a fixed polynomial in $|u|$ times $\exp(\Re \mathfrak{h})$, uniformly
in $i$. Only the cutoff depends on $v$. Its mixed derivatives are
bounded because each $u$ derivative contributes $\Lambda/s\le1$.
If $n\le \Lambda^2$, the $u$ support is bounded. Otherwise $n/s^2\ge1/2$
and Gaussian decay absorbs every polynomial. The product and each
derivative through order $r+4$ thus have $L^1$ norm $O(s^{-k})$.
Fourier inversion and integration by parts bound the scaled density
at $y$ by $K s^{-k}(1+|y|)^{-r-4}$ (differentiate along a largest
coordinate of $y$ for $|y|>1$). This density is that of the pushforward.
Total variation commutes with the invertible affine change of variables,
so the integral has no additional volume factor.
In fact, if $T$ denotes the displayed map then
$|T_\#\zeta|=T_\#|\zeta|$ by the disjoint images of the two Jordan parts.
Since $s\ge \Lambda$, $|z-(n+1)m|/s\le |y|$ and the weighted radial tail is bounded
by $K s^{-k}\int_1^\infty t^{-3}\,dt$. This proves \eqref{eq:smooth}. The cutoff removes any
need for assumptions on characteristic functions away from zero.
The constants and a common lower bound on $\Lambda$ may be chosen over the
finite menu. No lower eigenvalue bound across different models is used.
\end{proof}

\paragraph{Passing to the infinite correction.}
For degree four, telescope the finite sum through $N-1$ before applying
it to $U$. The omitted kernel $\theta_\Lambda R_a\nu_a^N$ has
$\int(1+|z|)\,|\,\theta_\Lambda R_a\nu_a^N\,|(dz)=O_\Lambda((1+N)^{-3/2})$
by \eqref{eq:smooth}. Thus the identity for $D_a(I-\nu_a)$ holds in
variation weighted by $1+|z|$. This weight is submultiplicative under
addition, so convolution by a measure with finite first moment is
continuous in this norm. In particular the identity acts on the
possibly discontinuous, linearly growing $U$ without a weak-limit argument.

\subsection{Truncation for degrees two and three}\label{sec:truncation}
\begin{proof}[Proof of Theorem~\ref{th:joint} for degrees two and three]
Repeat the degree-four argument with $k=j+1\in\{3,4\}$ and
$D_a=\sum_{n<N}\theta_\Lambda R_a \nu_a^n$. Form $D,d,W$ as before and $\Kern_N=W\phi_\Lambda$.
Since $d=O(\Lambda^{2-k})$ uniformly in $N$, one fixed $\Lambda$ suffices.
Put $b_3(N)=\sqrt N$, $b_4(N)=\log(2+N)$ and $s_n=\sqrt{\Lambda^2+n}$.
By \eqref{eq:smooth},
\[
 \int |z| \Kern_N(dz)\le K\left(1+\sum_{n<N}(1+n+s_n)s_n^{-k}\right)
 \le K b_k(N).
\]
The identity $D_a(I-\nu_a)=\theta_\Lambda R_a(I-\nu_a^N)$ leaves one tail in
\eqref{eq:transfer}. For $F=\Kern_N U$,
\[
 1+\nup_aF-F=\Kern_N(I-D_a)g_a+W\phi_\Lambda R_a \nu_a^N U
 \ \ge -K(\Lambda^2+N)^{-(k-1)/2}.
\]
The first term is nonnegative by \eqref{eq:positive}. For each shift $w$
of $W$ subtract $U(x-w-(N+1)m_a)$ inside the mass-zero integral
against $\phi_\Lambda R_a\nu_a^N$. Subadditivity and \eqref{eq:smooth} bound
the tail uniformly in $w,x$. Since $|F-U|\le Kb_k(N)$, the same stopped
argument as in the body gives
\[
 U_\nu(x)\le(1+K N^{-(k-1)/2})U_{\nup}(x)+K b_k(N).
\]
Take $N=\lceil(2+|x|)^{2/3}\rceil$ for $k=3$ and
$N=\lceil2+|x|\rceil$ for $k=4$. Linear growth and interchange of the
menus complete the proof.
\end{proof}

\subsection{Removing moment conditions on some labels}\label{mc5}
In this subsection $S^{\mathrm{raw}}$ is the cumulative raw score and $V_{0,\nu},V_{0,\nup}$
denote the target identification costs. Let $\W_0$ be the common dual optimal set in the original menu, $w$ a relative
interior point and $\Pi=\Pi_0$ the orthogonal projector onto
$\operatorname{span}(\W_0-\W_0)$. Define
\[
 \mathcal J=\{a:w^\top m_a<C\ \text{or}\
                  \operatorname{tr}(\Pi\operatorname{Cov}_{\nu_a}(X)\Pi)>0\},\qquad
 \Ex_\nu(B)=1+U_\nu(B\one)-b.
\]
Thus $\Ex_\nu(B)$ is the infimum of $\Ex(\tau)$ over certificates
for $B\one$ under $\nu$.
\paragraph{Restricted comparison.} Suppose all labels have the same means and covariances
across the two models. Impose the degree-four match of Theorem~\ref{th:joint}
only on labels outside $\mathcal J$. Then $\Ex_\nu(B)\asymp \Ex_{\nup}(B)$, hence
$1+(V_{0,\nu}(B)-B/C)_+\asymp 1+(V_{0,\nup}(B)-B/C)_+$.

\begin{proof}
First change the laws on the complement of $\mathcal J$ by
Theorem~\ref{th:joint}. This changes the value by $O(1)$ and leaves
the dual geometry fixed. The hybrid is a valid model by the same
second-moment distinguishability test as in Corollary~\ref{cor:hull}. It remains to compare two
models differing only on $\mathcal J$.

Run a source certificate within one draw of the infimum and put
$\Ex=\Ex(\tau)=1+\E\tau-b$. For each $a\in\mathcal J$ its count satisfies
\begin{equation}
 \PP(N_a\ge n)\le K \Ex/\sqrt n,\qquad n\ge1.\label{mceq9}
\end{equation}
Indeed put $M^{\mathrm{raw}}_n=S^{\mathrm{raw}}_n-\sum_{i\le n}m_{a_i}$. For every $v\in\W_0$ we have
$B\le C\tau+v^\top M^{\mathrm{raw}}_\tau$. A relative ball at $w$ yields
$\rho\norm{\Pi M^{\mathrm{raw}}_\tau}\le C\tau-B+w^\top M^{\mathrm{raw}}_\tau$ for some $\rho>0$.
The same right side dominates the sum of drift losses
$C-w^\top m_{a_i}$. The expected right side is $C(\Ex-1)$, which treats lossy actions.
For the others, stop $\Pi M^{\mathrm{raw}}$ at $\tau$ or first exit from radius $\sqrt n$.
The stopped first absolute moment is at most $K\Ex$ by conditional Jensen.
The exit probability is thus at most $K\Ex/\sqrt n$ and the stopped second
moment at most $K\Ex(\sqrt n+K)$ by bounded jumps. Isometry bounds the
expected stopped count by the same order. On no exit the count is final,
which proves \eqref{mceq9}.

\paragraph{A block estimate by smoothing.}
For each label $a\in\mathcal J$ a block of length $\ell$ can be coupled
so its two totals have mean square difference $O(\sqrt\ell)$. To see this,
smooth the two laws of the totals with the fixed $\phi_\Lambda$ above. Their
difference is the sum of $\ell$ convolutions
$\phi_\Lambda(\nup_a-\nu_a)\nu_a^j \nup_a^{\ell-1-j}$. By the mixed form of \eqref{eq:smooth} with $k=3$ each term has
second absolute moment about $\ell m_a$ of order at most
$(\Lambda^2+\ell-1)^{-1/2}$. Consequently the absolute difference
of the smoothed densities integrated against $\norm{z-\ell m_a}^2$ is
$O(\sqrt\ell)$. Couple their common mass identically and their remaining
masses independently, then sample each unsmoothed total conditionally on its smoothed value.
The squared cost of removing each smoothing noise has fixed
expectation $\int |z|^2\phi_\Lambda(z)\,dz$. Conditional sampling supplies the individual increments on Euclidean space.

\paragraph{Completing the adaptive transfer.}
Use a separate observation sequence for every changed label. In its own
count, partition into $[0,1)$ and $[n,2n)$ for dyadic $n\ge1$. Partition
the latter into successive blocks of length $\lceil n^{2/5}\rceil$, with
a possibly shorter final block. Generate the array of paired blocks independently across labels
and blocks, with a fresh pair each time. On the first source request in a block,
draw that entire destination block and conditionally generate the source
block from the coupling. Reveal only the requested prefix to the simulated
source. The remaining entries are cached. For unchanged labels, use the
same increment directly. Decision kernels on action and evidence histories
suffice, since at the target they reproduce the joint law by induction.

The independent arrays describe the joint law only. Implementation
uses fresh destination draws and a conditional kernel for the simulated
source block. The source policy sees no unrequested entries.
An interval is opened independently of its fresh block array and with
probability at most $K\Ex/\sqrt n$ by \eqref{mceq9}. Conditional on opening, the
errors of the full block totals in that array are independent, centered,
and each has second moment $O(n^{1/5})$. The expected maximum norm of
their partial sums is therefore
\[
 O\left((n^{3/5} n^{1/5})^{1/2}\right)=O(n^{2/5})
\]
by the martingale maximal inequality. For a stop inside a block add the
unread source suffix of norm at most $K n^{2/5}$. Only one opened block per label can still be partially used at termination.
The \emph{length} of that suffix equals the extra draw count.
To see both bounds at once, on the last opened block the destination
total minus the consumed source prefix equals the full block difference
plus the unread source suffix sum. No independence of that suffix from
the stopping decision is required. Taking a maximum
before using the source stopping rule is essential. The two expected total
errors, in number of draws and in norm of the cumulative evidence, are
each bounded by
\[
 K+K\Ex\sum_{j\ge0}2^{-j/10}=O(\Ex).
\]
Finish by a destination fallback cycle, whose conditional expected cost
is at most a constant times one plus the evidence error. The destination
expected duration is at most $\E\tau+O(\Ex)$. Reversing the models proves
the restricted comparison.
\end{proof}

\subsection{Reducing a possible failure of covariance sufficiency to one action}\label{sec:finite}
Call two models comparable when their $\Ex_\nu,\Ex_{\nup}$ from Section~\ref{mc5}
agree up to fixed factors as $B$ grows. This is an equivalence relation.
Write $m_*=\binom{r+4}{4}+r$.

\paragraph{Claim.}
If two models with the same target means and covariances fail to be
comparable, such a pair exists with all unchanged labels supported on
at most $m_*$ points each. Only one label $a$ differs. At this label,
the two supports together have at most $2m_*$ points and
\[
 w^\top m_a=C,\qquad \Pi\operatorname{Cov}_{\nu_a}(X)\Pi=0 .
\]
Writing $s$ for the rank of $\operatorname{Cov}_{\nu_a}(X)$, at most
$\binom{s+2}{2}+r+1$ masses change. On the changed atoms the direction
preserving the first two moments, mass and all tilt normalizations
is unique up to scale.

\begin{proof}
For each label separately apply Carath\'eodory's theorem on the compact
support of the score law to the nonconstant monomials through degree
four and the $r$ functions $e^{-x_j}$. At most $m_*$ atoms preserve
all these integrals. Tilting by $e^{-x_j}$ defines the new rival laws
and pairwise distinguishability follows from the second-moment test
in Corollary~\ref{cor:hull}. By Theorem~\ref{th:joint} these replacements
preserve comparability with the respective originals. Switch one label
at a time between the resulting menus. Every intermediate model preserves
target means and covariances and hence distinguishability. Some adjacent
pair fails comparability. Section~\ref{mc5} forces its changed label
outside $\mathcal J$.

On the union of its supports let the columns of $F$ evaluate the monomials
through degree two including the constant and the $r$ tilt functions.
Both supports are in the same affine $s$-plane. Restricting the polynomials
to this plane gives $\operatorname{rank} F\le\binom{s+2}{2}+r$.
For the remaining signed mass change $d\in\ker F$, choose a nonzero
$h\in\ker F$ of smallest support contained in that of $d$ with
$h_i d_i\ge0$. Such a choice exists whenever $d\ne0$ since $d$ qualifies.
The kernel on this support has dimension one. Otherwise we could move
along an independent kernel vector in one of the two directions until
a first coordinate vanished, preserving the prescribed signs.
Hence at most $\operatorname{rank} F+1$ coordinates are used.
Step by $\lambda h$ with $\lambda=\min_{h_i\ne0}|d_i/h_i|$.
No mass crosses its final value and the remaining support shrinks.
Repeat finitely often. Some adjacent pair still fails comparability.

At six hypotheses $r=5$. If $\Pi=0$, the stabilization proof in
Section~\ref{sec:powers} gives bounded cost in both models. That proof
uses no dimension bound. Otherwise $s\le4$ by silence, so at most
$\binom{6}{2}+5+1=21$ masses need to change.
\end{proof}

\clearpage
\section{Proof of Theorem~\ref{th:five} and sharpness at five}\label{app:five}
Use the normalized notation of Sections~\ref{sec:model}--\ref{sec:five}.
The mean-correction argument and all of Section~\ref{sec:powers} hold for
arbitrary finite $r$. Only the dimension count and the treatment of a
third failure here require $r\le4$. Sections~\ref{sec:powers}--\ref{sec:price}
prove the certificate bounds. Section~\ref{sec:tests} transfers them to tests
and proves KL sufficiency through four hypotheses. Section~\ref{sec:examples}
gives examples for the different cases.

\subsection{Geometry of the dual sets}
The dual sets increase, so the spaces $\HH_i$ are nested.
If $\HH_0=0$ or two successive spaces coincide, the menu stabilizes,
since a repeated restriction removes nothing. Thus before a first
failure dimensions start at least at one and increase strictly.
As $\HH_i\subseteq\one^\perp$, failure at the third restriction
requires four rivals and dimensions $(1,2,3)$. Three successes imply
stabilization. If $\ri\W_0$ meets $\ri\W_i$, then $\ri\W_0\subseteq
\ri\W_i$, since a supporting equality at a relative interior point
of $\W_0$ holds throughout $\W_0$. We may fix any $w\in\ri\W_0$
throughout the proof.

\paragraph{Mean corrections.}
Put $\D_i=(\spn\W_i)^\perp$. A sufficiently small vector $d$ can
be realized as an extra mean on $\M_i$, after discarding a nonnegative
surplus, exactly when
\begin{equation}\label{eq:mean}
              v^\top d\le0\qquad(v\in\W_i).
\end{equation}
Indeed $\operatorname{conv}\{\mu_a:a\in\M_i\}-\R_+^r$ is a
polyhedron containing $\one$. Its supporting normals at $\one$,
normalized to sum one, are precisely $\W_i$. Only active facets
matter locally. Thus a displacement $d$ satisfying \eqref{eq:mean}
can be requested in any $m\ge K|d|$ draws by using a fresh mixture
of mean $\one+d/m+s$, $s\ge0$, each time. If $v^\top d=0$ for
a dual weight, then $v^\top s=0$ and all used actions are tight
at $v$, meaning $v^\top\mu_a=1$. For $d\in\D_i$ this holds for
every weight in $\W_i$. Choose mixtures measurably by enumerating
linear programming bases. Use zero draws for zero displacement
unless a duration is specified.

\paragraph{Accounting.}
Write $L=w^\top S$. A fixed distinguishing cycle completes any
certificate from maximum positive deficit $d$ in expected time
$O(1+d)$ by summing bounded concentration tails after $K(1+d)$
cycles. All schedules below use actions tight at $w$ before that
final completion. Thus expected draws in the schedule equal
expected final $L$ by optional sampling. Discarding a surplus with
zero $w$-weight only decreases virtual evidence. We always retain
the actual $L$. The schedules below have deterministic time caps
before completion (in stabilization the successful gaps contract).
Constants $c,K>0$ may change between uses.
\subsection{The two powers and stabilization}\label{sec:powers}
For lower bounds expose the private coins initially, making the selected
label predictable. When centering a fresh mixture in an upper bound, use
the history before drawing the label. Observations are fresh in either
filtration. We use the same convention in Appendix~\ref{app:six}.

Let $\Pi_i$ project onto $\HH_i$. At an integrable certificate $\tau$
write $M$ for the centered evidence martingale and $N_i$ for the
number of draws outside $\M_i$. Set
\[
 \Ex=\Ex(\tau)=1+\E\tau-b,\qquad \Slack=\tau-b+w^\top M_\tau,\qquad
 f_i(x)=\max_{v\in\W_i}(w-v)^\top x .
\]
For every $v\in\W_i$, $b\le v^\top S_\tau\le\tau+
v^\top M_\tau+KN_i$. Thus $\Slack\ge0$, $\E \Slack=\Ex-1$, and
\begin{equation}\label{eq:force}
 \Slack+KN_i\ge f_i(M_\tau)\ge (w-w_i)^\top M_\tau+c_i|\Pi_i M_\tau|
\end{equation}
by a relative ball about $w_i\in\ri\W_i$, taking $w_0=w$.

\paragraph{One stopped estimate.}
Let $\E\tau<\infty$. For a bounded-jump martingale $U$ starting at
zero with predictable variance trace $\Clock_n=\sum_{k\le n}
\E[|\Delta U_k|^2\mid\mathcal F_{k-1}]$, one has
\begin{equation}\label{eq:tail}
 \PP(\Clock_\tau\ge m)\le K \E|U_\tau|/\sqrt m,\qquad m\ge1.
\end{equation}
Put $\sigma=\tau\wedge\inf\{k:|U_k|\ge\sqrt m\}$. Integrability and
bounded jumps give $L^2$ convergence of $U_{\tau\wedge n}$, hence
$\E|U_\sigma|\le\E|U_\tau|$ by conditional Jensen. By isometry and
bounded overshoot,
$\E \Clock_\sigma=\E|U_\sigma|^2\le(\sqrt m+K)\E|U_\tau|$.
Now $\{\Clock_\tau\ge m\}$ is contained in the union of
$\{|U_\sigma|\ge\sqrt m\}$ and $\{\Clock_\sigma\ge m\}$. Apply Markov
to these events separately.

\paragraph{Failures.}
Suppose restriction $i+1$ fails, $i=0,1$. Consider a sequence with
$\Ex=o(\sqrt b)$. With probability tending to one the variance trace
of $\Pi_i M$ through $\tau$ exceeds $cb$. Indeed
$\E|M_\tau|^2=O(b)$ and $\Slack\ge0$ give $\tau/b\to1$ in probability.
The empirical action frequencies are therefore asymptotically optimal,
since $S_\tau-M_\tau\ge(b-|M_\tau|)\one$. On the compact set of
optimal allocations on the original menu the average of
$\tr(\Pi_i\Sigma_a\Pi_i)$ has strictly positive minimum. A zero
would give an allocation surviving all restrictions through $i+1$
by nesting. This proves the variance claim. By \eqref{eq:tail}
and \eqref{eq:force}, $\E f_i(M_\tau)\ge c\sqrt b$ since the
linear term has mean zero. For $i=0$ this contradicts the assumed
cost. For $i=1$, $\E f_i(M_\tau)^2=O(b)$ gives $N_1\ge c\sqrt b$
with probability bounded below by Cauchy--Schwarz and Markov on $\Slack$.
Every such draw contributes positive variance trace to $\Pi_0 M$.
Applying \eqref{eq:tail} again yields
$K\Ex\ge\E|\Pi_0 M_\tau|\ge c b^{1/4}$. This excludes any sequence
with $\Ex=o(b^{1/4})$.

\paragraph{Matching upper bounds.}
A fixed optimal mixture for $\lceil b\rceil$ draws leaves expected
deficit $O(\sqrt b)$. After one success instead use an optimal
mixture on $\M_1$, subtracting its fixed mean surplus over $\one$
per draw in the virtual scores $S$. Each selected label is tight
throughout $\W_0$, so the surplus is orthogonal to $\W_0$ and
$\Pi_0 S=0$ pathwise. Put $x=S-L\one\in\D_0$, $R=b-L$.
Then $x$ is a martingale and disposal preserves $L$.
Stop the mixture when $R\le K_1|x|+K_0$ or at $\lceil 2b\rceil$.
Choose $K_1$ large enough for the draw bound following \eqref{eq:mean} and $K_0$ larger than one jump
of $R-K_1|x|$. Failure to cross costs $O(be^{-cb})$ by concentration
of $L$ and direct cycle completion. At crossing $R\ge K_1|x|$.
Stopped isometry gives
$\E[R\one_{\mathrm{cross}}]=O(\sqrt b)$. Request $-x$ on $\M_0$ in
$\lceil R\rceil$ draws and finish by the cycle. Conditional expected
deficit is $O(1+\sqrt R)$ by bounded variance. Expected scheduled
progress is at most $b+O(1)$, including the time cap on failure,
so Jensen gives the fourth root.

\paragraph{Stabilization.}
If $\M_i=\M_{i+1}$, work only on $\M_i$. At a state
$S=L\one+x$ with $x\in\D_i$, $R=b-L$ large and $|x|\le\varepsilon R$,
request $-x$ in $\lfloor R/2\rfloor$ draws for small fixed $\varepsilon$.
After surplus disposal the new $x$ is in $\D_i$ pathwise by
tightness throughout $\W_i$ and silence on $\HH_i$.
It is a centered sum on the block. In fact if the disposed block
increment equals $m\one-x+M'$ for $m$ draws, the new residual is
$M'-(w^\top M')\one$. Here $M'$ includes label randomness. Except with conditional
probability $Ke^{-cR}$, the new gap $R'$ is in $[R/4,3R/4]$
and $|x'|\le\varepsilon R'$. On failure complete by the cycle, at
expected additional cost $O(1+R)$ given the failed state, including
any common overshoot. Start at $x=0,R=b$. Otherwise repeat to a fixed final gap.
The error costs sum to $O(1)$ since each dyadic range contains
boundedly many block starts. Expected scheduled progress is at
most $b+O(1)$ by the same overshoot bound. This proves bounded cost.

\subsection{Two scalar corrections}\label{sec:geometry}
Assume now the first failure is at restriction three. Then
$\dim\D_i=2-i$ for $i=0,1,2$. Choose a unit vector $e$ along
$\HH_0$ and a unit vector $f$ spanning $\HH_1\ominus\HH_0$.
Choose a unit $d$ spanning $\D_1$, and put $v=f-(w^\top f)\one$.
With $H=e^\top S$, $z=f^\top S$, define $y$ by
\[
 S=L\one+(e-(w^\top e)\one)H+vz+dy .
\]
Thus $v,d$ span $\D_0$. A base of mean $\one$ exists on $\M_2$ because
each label used by an optimal allocation there pairs to one on
all of $\W_2$, which is full dimensional in the simplex.
Every base preserves $H,z$ pathwise and has positive $y$ variance,
since otherwise it survives the failed restriction.

\paragraph{Three controls.}
Use \eqref{eq:mean} with the specified surplus discarded on each draw.
\begin{enumerate}
\item A request along $d$ of either sign uses $\M_1$, leaves $H$
unchanged and adds centered noise to $z$. Indeed the selected actions
are tight throughout $\W_1$ and the surplus lies in $\D_1$.
A fixed mixture on $\M_1$ also gives a centered wait in $z$ of
positive variance, with zero $y$ drift. Mix small opposite requests
along $d$ equally. If both used only $\M_2$, all of $\W_2$ would
annihilate $d$, impossible. An action outside $\M_2$ in these
mixtures has positive $z$ variance.
\item A request along $v$ of either sign uses $\M_0$. Given a target $z_*$ and
signed distance $x=z-z_*$, request a change
of $-x$ in $z$ using $\lceil K|x|\rceil$ draws. Retain actual $L$
and replace the remaining increments of the plan by their requested
totals. Charge the norm of the discarded centered contrast error.
Its conditional mean is $O(1+\sqrt{|x|})$. For $x=0$ skip the plan. This paid plan resets
virtual $z$ to $z_*$ exactly, keeping virtual $H,y$ unchanged.
\item A relative boundary supplies a one-sided control. If $w\notin
\ri\W_1$, a supporting hyperplane at $w$ within the affine hull
contains $\W_0$. Orient $f$ so $u^\top v\ge0$ for all $u\in\W_1$.
A small request along $-v$ on $\M_1$ thus gives a fixed negative
$z$ drift and zero $y$ drift with $H$ fixed. Tightness at $w$
extends to $\W_0$, and the surplus is orthogonal to $\W_0$.
If $w\in\ri\W_1$ but $w\notin\ri\W_2$, the same argument with
$\W_1$ inside $\W_2$ orients $d$ so a small request along $-d$
is feasible on $\M_2$. It leaves both $H,z$ fixed. Indeed the
supporting hyperplane contains $\W_1$ and the actions are tight
throughout $\W_1$. This argument includes a zero weight coordinate.
\end{enumerate}

\subsection{A single schedule for all three cases}\label{sec:schedule}
Use levels $h_j=b2^{-j}$, $0\le j\le J$, down to a fixed large
constant. Put $u_j=16+\min(j,J-j)$. Since $u_j/u_{j-1}\le17/16$ and $(17/16)2^{-1/4}<1$,
both $A_j=u_j\sqrt{h_j}$
and $T_j=u_j h_j^{1/4}$ decrease by at least a fixed fraction.
The targets after correction in block $j$ are
\[
\begin{array}{@{}lccc@{}}
\toprule
\text{Available control}&y_j&z_j&\text{Total expected charge}\\
\midrule
\text{Centered waits only}&0&0&O(\log b)\\
\text{Negative drift in }z&0&T_j&O(1)\\
\text{Quiet negative drift in }y&A_j&0&O(1)\\
\bottomrule
\end{array}
\]
Enter with $b-L=h_j+O(1)$, virtual $H=0$ and $z$ within a bounded
overshoot of its previous target. Start at zero. First request
$y_j-y$ in mean, using the quiet direction for negative requests
when available. A fractional last step can be mixed with the base.
From the resulting $z$, run the centered wait to cross $z_j$.
If starting above $z_j$ with negative $z$ drift available, use
that drift instead. Carry the bounded overshoot on a hit. On a
centered miss use the paid plan with $z_*=z_j$. Fill with the base to $L\ge b-h_j/2$.

\paragraph{Crossing bound.}
From distance $x>0$ cap the centered wait at $n$ steps and reflect
if necessary. The stopped distance with sign has mean $x$ and
is bounded below by a negative constant. The centered displacement
therefore has first absolute moment at most $K(1+x)$.
By \eqref{eq:tail} a miss has probability at most $K(1+x)n^{-1/2}$.
The mean absolute residual on the miss, including its indicator,
is at most $x+K$. Cauchy--Schwarz gives expected paid charge at most
\begin{equation}\label{eq:miss}
                         K(1+x)n^{-1/4}.
\end{equation}
At zero skip the wait. A negative-drift crossing from above fails
with exponentially small probability for $x\le cn$ with small $c$.

\paragraph{Budgets and tails.}
Give the request, crossing and paid plan separate budgets
$n=\lfloor\varepsilon h\rfloor$, $h=h_j$, with $\varepsilon$ small enough
that maximal common jumps cannot reach the next level before the
fill. Cap the whole block at $\lceil K_b h\rceil$ with large $K_b$.
Abort before executing an overlong plan, on a negative-drift miss
or on fill failure. End the schedule on abort or after the last
block and complete the actual scores by the cycle.
For example, if $J_L\ge1$ bounds the absolute common jump, take
$3\varepsilon J_L<1/4$ and increase the smallest level to absorb the
entry overshoot. The fill then starts below its target. Even after
maximal downward jumps, its initial distance is at most $2h$.
Choose $K_b>3\varepsilon+4$ so failure to fill implies a deviation of
order $h$ in a deterministic remaining run of base draws conditional on the
history at fill entry. One can extend this run after a hit for the estimate.

For $j\ge1$ bounded martingale concentration gives
\begin{equation}\label{eq:entry}
     \PP(\text{reach }j,\ |y-y_{j-1}|>t)\le K\exp(-ct^2/h).
\end{equation}
On completion of the preceding block the error is the sum of
centered $y$ increments, omitting the paid plan. Stop this sum
also on abort, centering mixtures before drawing the label.
Pad this stopped sum with zero increments to the deterministic cap
$\lceil 2K_bh\rceil$. On the event of reaching the next block the padded
sum equals the entry error there, because the preceding request exactly
recenters its conditional mean and the crossings have zero $y$ drift.
This proves the joint bound without conditioning on success.
For a random request length $m$, the length is fixed from the
entry state before its fresh labels are sampled. Thus, conditionally
on entry, a centered request sum has second and fourth moments at most
$K m$ and $K m^2$ by bounded concentration. A rejected request adds
zero to the stopped sum. Since
$u_j=O(1+\log h)$, all targets are uniformly $o(h)$.
Thus request rejection has probability $O(e^{-ch})$. The same
holds for an excessive crossing input or paid residual by concentration
of the centered $z$ increments of the request and centered wait.
Indeed, on reach the old target and overshoot differ from the new
target by $o(h)$ uniformly. A paid length exceeding $n$ requires
a residual at least $(n-1)/K$. This forces a deviation of order $h$
in the request or in the wait stopped at its crossing or deadline.
Use the stopped sums padded to $n$, without conditioning on a miss.
The drifted crossing bound and unit mean progress give the same
estimate for remaining aborts. On abort the virtual deficit is
$O(h+|y_{\mathrm{entry}}|)$ and its expectation with abort indicator
is summable by \eqref{eq:entry} and Cauchy--Schwarz. At normal
completion the expected virtual deficit is bounded by the final
block estimate. To see why repeated corrections do not amplify paid
errors, compare increments on the realized virtual schedule. Every free
discard subtracts a nonnegative vector from the virtual scores. Each
paid plan retains the realized $L$ and replaces only the contrast
increments by their requested totals. Thus the difference between actual
and virtual scores is the sum of all discarded surpluses and a fixed
linear image of the paid errors. No comparison of feedback policies on
two different starting states is needed. In symbols, if $s_i\ge0$
are discarded surpluses and $e_i$ are realized minus requested
contrast increments on paid plans after subtracting their specified surpluses, then
\[
 S^{\mathrm{act}}-S^{\mathrm{virt}}=\sum_i s_i+T_0\sum_i e_i ,
\]
where $T_0$ reconstructs scores from contrasts at zero common progress.
This holds also at an abort, since budget rejection precedes a plan.
Actual deficit is at most virtual deficit plus
a fixed multiple of all charges. Expected scheduled draws are
at most $b+O(1)$ by the common progress bound.

\paragraph{Summing charges.}
All estimates include the indicators of reaching the operations.
With zero targets the admitted request length has mean $O(\sqrt h)$,
giving $\E x=O(h^{1/4})$ by isometry. Equation~\eqref{eq:miss}
costs $O(1)$ per block. The initial block in both buffered cases
also costs $O(1)$ since $u_0=16$.

With $z_j=T_j$, the request length has second moment $O(h)$,
so its centered $z$ change has fourth moment $O(h)$ by conditioning
on the entry state. For $j\ge1$ the preceding target exceeds
$T_j$ by at least $cu_jh^{1/4}$. Thus expected shortfall below
$T_j$, allowing for bounded overshoot, is $O(h^{1/4}u_j^{-3})$
by the fourth moment. More explicitly, for a centered change $Z$ and
gap $g\ge cu_jh^{1/4}$ after allowing for the overshoot, use
$\E(-Z-g)_+\le \E|Z|^4/g^3$. Only a shortfall needs the centered wait.
The cost $O(h^{-1/4}+u_j^{-3})$ is summable.

With $y_j=A_j$, only a positive request adds $z$ noise. After
the initial block this requires a deviation of at least $cu_j\sqrt h$
from the preceding target. Equation~\eqref{eq:entry} and conditional
isometry bound the expected absolute $z$ change by
$Kh^{1/4}\sqrt{u_j}e^{-c'u_j^2}$. Indeed the admitted length $m$
has $\E m\le K u_j\sqrt h$ and the positive request event $E_+$
has probability at most $K e^{-c u_j^2}$. Use
$\E[\one_{E_+}\sqrt m]\le\sqrt{\PP(E_+)\E m}$. Hence the cost is again summable,
since each $u_j$ occurs at most twice.

\subsection{The logarithmic lower bound}\label{sec:price}
It remains to treat $w\in\bigcap_{i=0}^2\ri\W_i$. Now $w>0$
since $\W_2$ is full dimensional in the simplex. A tight label
in $\M_i$ has mean orthogonal to $\HH_i$ by perturbing $w$ both ways.
Thus all tight labels fall into the following three classes.
\[
\begin{array}{@{}llll@{}}
\toprule
 &\Delta H&\Delta z&\Delta y\\
\midrule
\M_0\setminus\M_1&\text{centered, noisy}&\text{arbitrary}&\text{arbitrary}\\
\M_1\setminus\M_2&0&\text{centered, noisy}&\text{arbitrary}\\
\M_2&0&0&\text{centered, noisy}\\
\bottomrule
\end{array}
\]
Here noisy means positive variance. Call the rows transfers,
repairs and bases. Use actual scores and put $h=b-L$.
We construct a nonnegative function $V$ with conditional drift at
least $c/h$ on every tight draw for $h$ large. Dependence among
the increments is unrestricted.

\paragraph{One convex function, twice.}
Use
\[
 Q(s,t)=\max_{|v|\le1}\{vs+(1-v^2)t/2\}
       =|s|+(t-|s|)_+^2/(2t),\qquad t>0 .
\]
It is jointly convex and $1/2$-Lipschitz and nondecreasing in
$t$. For a centered noisy jump $\Delta s$ and large $t$,
freezing $t$ earns at least $c/t$ when $|s|<t$. Indeed $Q(s,t)=t/2+s^2/(2t)-(|s|-t)_+^2/(2t)$.
Thus twice $t$ times the expected gain equals
$\E[(\Delta s)^2]-\E[(|s+\Delta s|-t)_+^2]$. Only the outward sign
can overshoot. Both signs carry positive second moment, uniformly
by finiteness. For $|s|\ge t$ use Jensen on $|s|$ even if the
width changes.

First put $W=h+\lambda y^2$, $\rho=\alpha W^{1/4}$ and
$x=Q(z,\rho)$. Fix $0<\lambda\le1$ so $\lambda\sigma^2\le1$ for
every base variance $\sigma^2$ of $\Delta y$. Bounded jumps imply
$|\Delta\rho|\le K\alpha^2/\rho$. Thus for small fixed $\alpha$
the frozen gain on repairs gives $\E\Delta x\ge0$ everywhere.
More explicitly, on $|z|<\rho$ the lower bound is
$(c-K\alpha^2)/\rho$ by the width Lipschitz bound. On $|z|\ge\rho$,
$Q(z,\rho)=|z|$ and the new value dominates $|z+\Delta z|$.
These two arguments require no conditional centering given the new width.
The bound on $\Delta\rho$ is uniform even for $|y|\gg\sqrt h$,
since $|\Delta W|\le K\sqrt W$ and $\alpha W^{-1/4}=\alpha^2/\rho$.
On a base, with $s=\lambda y^2/W$,
\begin{equation}\label{eq:rho}
 \E\Delta\rho=\frac{\rho}{4W}\big[-1+\lambda\sigma^2(1-3s/2)
                                      +O(W^{-1/2})\big].
\end{equation}
This follows by expanding $W^{1/4}$ using
$\E\Delta W=-1+\lambda\sigma^2$,
$\E[(\Delta W)^2]=4\lambda^2y^2\sigma^2+O(\sqrt W)$ and
$|\Delta W|\le K\sqrt W$. In fact the terms inside the brackets
are $\E\Delta W-3\E[(\Delta W)^2]/(8W)+O(W^{-1/2})$, so dependence
between the changes of $h$ and $y$ enters only in the error.
Convexity gives
$\E\Delta x\ge Q_t(z,\rho)\E\Delta\rho$.
Here $Q_t=0$ if $|z|\ge\rho$. Otherwise $x\le\rho$ and $\rho Q_t\le x$.
The supporting slope is taken before the jump in $\rho$, even if that
jump crosses $|z|$.

\paragraph{One integral interpolates between the two scales.}
For large fixed $\Lambda$ define
\[
 P_t=h+t^2/\Lambda,\qquad
 g(h,x)=\int_0^x P_t^{-1/4}\,dt,\qquad
 d=-g_h=\tfrac14\int_0^x P_t^{-5/4}\,dt .
\]
In this section $d$ denotes a derivative. We have
\begin{equation}\label{eq:gains}
 d\ge \frac{xg_x}{4P_x},\qquad d\ge c/h,\qquad
 |g_{xx}|=\frac{x}{2\Lambda}P_x^{-5/4}\le 2d/\Lambda .
\end{equation}
The middle bound follows by integrating up to $c h^{1/4}\le\rho/2\le x$.
On a repair or base, $|\Delta x|\le K$, $\E\Delta h=-1$.
Taylor expansion gives
\[
 \E\Delta g\ge (1-K/\Lambda)d+g_x\E\Delta x-O_\Lambda(h^{-5/4}).
\]
Indeed $|g_{xxx}|+|g_{hx}|=O_\Lambda(h^{-5/4})$ and
$|g_{hh}|=O_\Lambda(h^{-7/4})$ uniformly. Expand first in $h$ at the new
$x$, replace $g_h(h,x+\Delta x)$ by $g_h(h,x)$ at error
$O_\Lambda(h^{-5/4})$, then expand in $x$ through order two. The constant
in $K/\Lambda$ depends on the jump bound for $x$, independent of $\Lambda$.
For bases the only possible
loss in the linear term occurs for $x\le\rho$. There
$P_x/W\le1-s+O(W^{-1/2})$. In particular no bound on $y/\sqrt h$
is needed. Using $g_x\rho Q_t\le xg_x\le4P_x d$ gives
\[
 \frac{(-g_x\E\Delta x)_+}{d}
 \le\frac{4P_x}{\rho}(-\E\Delta\rho)_+ .
\]
By \eqref{eq:rho}, since $1-\lambda\sigma^2(1-3s/2)\ge0$,
the fraction of $d$ lost is at most
\[
 (1-s)\big[1-\lambda\sigma^2(1-3s/2)\big]+O(W^{-1/2}).
\]
With $q=\lambda\sigma^2\in(0,1]$ the gap before the error is
\[
 s+q(1-s)(1-3s/2)=(1-q)s+q\big[5/8+3(s-1/2)^2/2\big]\ge5q/8 .
\]
Let $q_*>0$ be the smallest base value of $q$. Choose $\Lambda$ with
$K/\Lambda<5q_*/32$. Then take $h$ large, since $W\ge h$ and
$h^{-5/4}/d=O(h^{-1/4})$. Thus on both types $\E\Delta g\ge c/h$.

\paragraph{A width that absorbs transfer noise.}
Choose the baseline $\ell$ so its derivative cancels the entire
integral defining $d$ at infinity.
\[
 c_\Lambda=\int_0^\infty(1+t^2/\Lambda)^{-5/4}\,dt,\quad
 \ell=c_\Lambda h^{1/4},\quad u=\epsilon(\ell+g),\qquad
 V=Q(H,u)-\epsilon\ell/2 .
\]
We have $\epsilon g/2\le V\le |H|+\epsilon g/2$. On repairs
and bases $H$ stays fixed. A supporting slope $m=Q_t(H,u)$
gives drift at least
$\epsilon[m\E\Delta g+(1/2-m)(-\E\Delta\ell)]\ge c/h$
by concavity of $\ell$ and $0\le m\le1/2$. Indeed
$-\E\Delta\ell\ge\ell_h$ on tight draws, and this nonnegative combination
with total weight $1/2$ is bounded below uniformly even for $m=0$.
The slope is evaluated at the pre-draw state, so no independence between
the width and progress increments is needed.

The cancellation gives
\[
 0\le(\ell+g)_h=\tfrac14\int_x^\infty P_t^{-5/4}\,dt
       \le K_\Lambda P_x^{-3/4},\qquad \ell+g\le K_\Lambda P_x^{1/4}.
\]
In particular $\ell_h$ cancels the integral to infinity, which is
essential when $x$ is much larger than $\sqrt h$. For the bounds split at $\sqrt{\Lambda h}$ or rescale by $\sqrt h$.
Since $g_x=P_x^{-1/4}$ and $P_x$ stays comparable along a bounded
step, $u|\Delta u|\le K_\Lambda\epsilon^2$ on every draw. Indeed the changes in
$h,x$ are bounded, and $P_x^{1/4}(P_x^{-1/4}+P_x^{-3/4})$ is bounded.
The frozen gain on $|H|<u$ is at least $c/u$, and the loss from
changing width is at most $K_\Lambda\epsilon^2/(2u)$.
Choose $\epsilon$ small, then the clock threshold $h_c$ large.
The frozen gain on a transfer now gives nonnegative drift of
$Q(H,u)$ with the changing width. Subtracting the baseline earns at
least $c h^{-3/4}$. On nontight draws the loss of $V$ is bounded.
All constants are fixed before $b$ grows. In particular choose $\lambda$
from the base variances, $\alpha$ from the repair jumps, $\Lambda$ from $q_*$,
then $\epsilon$ from the transfer jumps. Increasing $h_c$ last makes
both widths larger than their respective jump bounds.

\paragraph{Stopping.}
Write $h_k=b-L_k$ and let $T=\inf\{k:h_k\le h_c\}$.
Since $L_\tau\ge b$, we have $T\le\tau$ pathwise.
Take $h_c$ above the jump bound so $h_T$ stays positive and bounded.
Let $I$ count nontight draws to $\tau$. With $\Ex=1+\E\tau-b$, the drift decomposition gives
\[
 \Ex=1+\E(L_\tau-b)+\E\sum_{k\le\tau}(1-w^\top\mu_{a_k}),
 \qquad \E I+\E(\tau-T)\le K\Ex .
\]
Indeed optional sampling of common progress minus its predictable
drift gives
\[
 \E(\tau-T)=\E(L_\tau-L_T)+
 \E\sum_{T<k\le\tau}(1-w^\top\mu_{a_k})
 \le \E(L_\tau-b)+h_c+K\E I .
\]
This uses $L_T\ge b-h_c$ even on paths that later drop below this level. Use also the positive minimum
slack on nontight actions, if any. Since $w>0$, all terminal
contrasts cost $O(\Ex)$ in first absolute moment. Bounded jumps
give the same at $T$, hence $\E V_T\le K\Ex$ by $V\le |H|+\epsilon g/2$ and
$g(h_T,x_T)\le K(1+\sqrt{|z_T|}+|y_T|^{1/4})$. Stopped summation is justified by domination by
$K(1+b+\tau)$. Indeed before $T$ and at $T$ the scores and $h$
are $O(1+b+\tau)$, while $g\le K_\Lambda\sqrt{x}$. On nontight draws
$|\Delta V|\le K$ follows from $Q$ being Lipschitz in both variables,
bounded jumps of $H$ and the bound on $u|\Delta u|$ with $u$ bounded
away from zero. More precisely, $V\ge0$ and the conditional
one-step bound is $c/h_k-K\one_{\{a_{k+1}\ \text{nontight}\}}$
before $T$. The indicator is predictable under the convention of
Section~\ref{sec:powers}. Sum to $T\wedge n$ and let $n$ increase. The clock need not be monotone. If $J_L$ bounds a
jump in $L$, take $h_c>2J_L$. Before $T$,
$\log(h_k/h_{k+1})\le-\log(1-J_L/h_k)\le 2J_L/h_k$.
Telescoping and using $V\ge0$ at the initial state gives
\[
 \log(b/h_c)\le K\E\sum_{k<T}h_k^{-1}
       \le K'(\E V_T+\E I)\le K''\Ex .
\]
This proves the matching logarithmic lower bound.

\subsection{Simultaneous identification and KL sufficiency}\label{sec:tests}
Equation~\eqref{eq:bridge} already transfers the individual results.
We now give a single test for all targets.

\paragraph{One test attains all upper bounds.}
Construct the preceding certificates for each target at raw threshold
$B'=B+\log(2r)$. Each starts with
$n=\lceil\sqrt{B'}\rceil$ draws from a fixed mixture distinguishing
that target from every rival. The normalized threshold for target
$i$ is $B'/C_i$. For the two powers the initial optimal mixture lasts this long by bounded
jumps. For stabilization fix the same optimal mixture for the first
half-budget block, where the requested displacement is zero. In the third-failure case
prepend $n$ base draws inside the first block. They preserve
$H,z$, and change $L,y$ by $O(\sqrt b)$ pathwise. The initial
request still has length $O(\sqrt b)$ and its $z$ change has
expected magnitude $O(b^{1/4})$. The first charge stays bounded
and \eqref{eq:entry} is unchanged, since the request recenters $y$.
The prefix counts once in common progress. The constant change of
threshold preserves all the orders.

Use separate independent streams, advancing the candidate with
the largest current minimum log likelihood ratio against its rivals.
Use only its own observations for each stream. Commit to the first
stream with $n$ draws, retaining its history. Stop at its certificate
or restart after $\lceil B^2\rceil$ draws of that stream, using a
fresh distinguishing cycle until any truth certifies at $B'$.
Under any truth, each of the two phases costs error at most
$r e^{-B'}$ by the likelihood maximal inequality. For the first
phase apply it to the full standalone streams before selection.

For a wrong stream $j$ to get prefix draw $k+1$, $1\le k<n$,
its score against the truth at $k$ must exceed or equal $-ck$
or the true stream's minimum must have fallen below $-ck$.
The first probability is exponentially small in $k$ for small $c$
by negative mean under the truth, since distinguishability gives
positive reverse KL. The second is at most $r e^{-ck}$ by the
maximal inequality. Summation bounds the expected wrong draws
by a constant and the probability of wrong commitment by
$O(e^{-c'n})$. On correct commitment the true draws are bounded
by the standalone duration. The cap therefore costs $O(1)$ in
expectation on wrong commitment, and restart costs $O(1)$ since
its probability is $O(1/B)$ by Markov. This establishes the four
excess bounds in Theorem~\ref{th:five}.

For minimax cost subtract $B/\min_i C_i$, where $C_i$ denotes
the rate with target $i$. Take the largest order among the
minimum-rate truths by the common test and the individual lower
bounds. The full directed KL table supplies all means. Covariance
ranges at one truth suffice, since changing target transforms
the evidence linearly by $X_j\mapsto X_j-X_i$ with $X_0=0$,
and equivalent laws have the same almost sure affine identities.

\paragraph{Through four hypotheses.}\label{proof:four}
For $r\le3$ the target row and zero locations in the KL table
suffice. If $\HH_0=0$ use stabilization. If $\HH_0$ contains
a full-support vector, reverse its sign and rescale to obtain
$e_i-\sum_{j\ne i}\alpha_j e_j$ with all $\alpha_j>0$ summing
to one. Any action in a surviving optimal allocation has zero
increment on this contrast. For rival densities $L_j=dP_j/dP_0$
this says $L_i=\prod_{j\ne i}L_j^{\alpha_j}$. Equality of integrals
in the weighted arithmetic-geometric mean inequality forces
all rivals identical. Such an action, necessarily of mean $\one$
by tightness, suffices alone and is detected by KL zeros and means.
Without one the first restriction fails.

If every vector has a zero coordinate, the subspace lies
in one coordinate hyperplane since a finite union of proper
subspaces cannot cover it. The remaining nonzero possibility
is $r=3$ and $\HH_0$ a pair-difference line. A constant score difference is zero by normalization.
Thus the first restriction keeps exactly the experiments where
the pair agrees. On success $\HH_1$ is unchanged or the full
contrast plane. In the latter case the second restriction keeps
exactly the experiments on which all rivals agree. This proves the
KL assertion and completes the proof of Theorem~\ref{th:five}.\proofend

\paragraph{Keeping representatives.}
Group actions by their full directed KL tables. With at most four hypotheses
any representative per group preserves the target order. With five,
choose one surviving the most restrictions through the first three
or until failure. Inductively every reached menu retains exactly
the same mean vectors, hence the same dual sets and the same
success decisions. Theorem~\ref{th:five} proves that this choice
preserves the order at the specified target.

\subsection{Examples and boundary checks}\label{sec:examples}
\paragraph{Identical directed tables, different powers.}
Under absence let two independent fair signs $\epsilon_L,\epsilon_R$
be independent of calibration levels $U,V$, each uniform on
$\{\ell_-,\ell_+\}=\{1/4,1/2\}$. A scan has rival densities
\[
 (1+U\epsilon_L,\ 1-U\epsilon_L,\ 1+V\epsilon_R,\ 1-V\epsilon_R).
\]
Compare $U=V$ with independent levels. Every directed divergence
agrees. Within a site the joint law is unchanged, and across sites
$\E_0[L_i\log L_j]=\E_0\log L_j$ by averaging the sign of site $i$.
All densities integrate to one. Include four additional settings
in both menus. On each site assign $\ell_+$ to one sign and $\ell_-$
to the other in the displayed densities, independently choosing
the favored sign at each site to index the four settings.

Put $f(t)=-\tfrac12\log(1-t^2)$ and $C=(f(\ell_-)+f(\ell_+))/2$.
The scan achieves $C$. The settings force $w_1=w_2$, $w_3=w_4$
at optimum. The sole first contrast is $(1,1,-1,-1)$.
Every setting is noisy there since its two site products are
independent and nonconstant. The scan increment along it is
$\log((1-V^2)/(1-U^2))$. Thus independent calibration fails
immediately, giving the square root. Shared calibration leaves
only the scan and the second restriction fails, giving the fourth
root. With both scans available the shared one again survives.
This illustrates why arbitrary representative selection can fail.
Absence is uniquely hardest. A setting favoring a signal gives
divergence at least $\ell_+^2/2>C$ against absence by integrating
$\operatorname{arctanh} t\ge t$. Against another signal the
divergence only increases, by independence across sites and
opposite monotonicity within a site.

\paragraph{Both boundaries at the third restriction.}
Write $a=(1,1,-1,-1)$, $v=e_3-e_4$. For a given mean $m$
use $X_i=m_i+\operatorname{arcosh}(e^{m_i})\zeta_i$ under zero,
with one independent fair sign per listed group. Tilting by
$e^{-X_i}$ normalizes. The first five experiments are
\[
\begin{array}{@{}lll@{}}
\toprule
 &m&\text{Sign groups}\\
\midrule
\text{Base}&\one&12\mid34\\
R_\pm&\one\pm a/4&12\mid3\mid4\\
D_\pm&\one\pm v/8&1\mid2\mid3\mid4\\
\bottomrule
\end{array}
\]
The base and uniform weight give rate one. The restrictions remove
$D_\pm$, then $R_\pm$, then the base. The dual sets impose
$a^\top w=v^\top w=0$, then just $a^\top w=0$, then neither.
Uniform weight is relatively interior throughout, giving $\Theta(\log B)$.
Adding an action of mean $\one-v/8$ with groups $12\mid3\mid4$
imposes $v^\top w\ge0$ at the second menu and gives bounded cost.
Alternatively, give $R_-$ groups $12\mid34$ in the original menu.
It survives to impose $a^\top w\ge0$ at the third menu. This
also gives bounded cost, with the same dimensions $(1,2,3)$.

\paragraph{A boundary due to a zero weight.}
Use a base with groups $123\mid4$, one repair with mean
$\one+e_4/4$ and groups $12\mid3\mid4$, and two independent-sign
transfers of means $\one\pm(1,1,-2,0)/8$. The first dual set
satisfies $w_4=0$ and $w_1+w_2=2w_3$. Removing the transfers
leaves just $w_4=0$, and removing the repair gives the full
simplex. The uncovered coordinate allows downward disposal. The
excess is bounded although no action has a negative fourth shift.

\paragraph{Checking all four orders with identical target means.}
In the original five-action example keep the shifts fixed. The
two quiet groups of the base can instead be merged into a single
group, giving bounded cost. Splitting the base into $12\mid3\mid4$
and taking independent signs on both repairs leaves only the base
after the first restriction, so the second fails. Giving all actions
independent signs makes the first restriction fail. These three
variants and the original example realize all four orders.

\section{Proof of Theorem~\ref{thm:main} and extensions}\label{app:six}
After constructing the experiments in Section~\ref{sec:family}, we derive
two inequalities for the planar profile in Section~\ref{sec:plane}.
The lower bound in Section~\ref{sec:lower} uses the first inequality and
the policy in Section~\ref{sec:upper} uses the second.
Section~\ref{sec:test} transfers the bounds to tests. After an extension
to covariance cones in Section~\ref{sec:cone}, we return to the original
family in Section~\ref{sec:list} to prove the assertion about preassigned sequences.

\subsection{Keeping every directed divergence fixed}\label{sec:family}
Write $c(t)=\log\cosh t$ and $J(m)=m+\operatorname{arcosh}(e^m)\,\zeta$
for a fair sign $\zeta$. We specify the law of $X$ under zero.
Since $\E_0 e^{-X_j}=1$, tilting by $e^{-X_j}$ defines rival $j$.
Use independent randomness unless specified. For $v\in\R^3$ let
$\widetilde v=(v_1,v_1,v_2,v_3)$. Choose $t>1$ and
\[
 \PP(T=1)=\omega,\quad \PP(T=t)=1-\omega,\quad \omega\tanh 1=(1-\omega)t\tanh t,
 \qquad C=\E c(T).
\]
The menu below has rate $C$. Each use draws fresh variables.

\paragraph{Base and transfers.}
The base uses one copy of $J(C)$ on the first four entries and an
independent copy on the fifth. The four transfer mean vectors are
$(\widetilde v,C)$ for
$v=C\one\pm(C/3)(e_i-e_3)$, $i=1,2$.
For any one such mean vector $m$, use five independent Bernoulli
bits of parameter $\epsilon_0$ at zero. Under rival $j$ change only
bit $j$ to parameter $u_j>\epsilon_0$ solving
$\kl(\epsilon_0,u_j)=m_j$ for binary KL. The solution exists by strict
increase and tends to $1-e^{-m_j}$ as $\epsilon_0\downarrow0$.
Take a common fixed $\epsilon_0$ so small that
$d_j=\kl(u_j,\epsilon_0)>C$ for every transfer and rival.
Divergences from $j$ to zero and to another rival $k$ are
$d_j$ and $d_j+m_k$. Each transfer thus distinguishes all pairs.

\paragraph{Two repairs.}
Let $q_1=(1,1,-1)$ and $q_2=(1,-1,1)$. A repair observes
\[
              X=(c(T)\one+T\zeta\,\widetilde q_I,\ J(C+1/4)).
\]
In the first repair, $\PP(I=1\mid T)$ equals $1-z$ at $1$ and
$z$ at $t$, with $1/2\le z<1$. The second interchanges the columns.
The sign is fair conditionally on $(T,I)$. Thus each tilt normalizes
and each marginal law stays fixed. The support is fixed, so its
difference span, the covariance range, is fixed too. For $j,k\le4$
both nonzero, integrating the sign under the tilt gives
\[
 D_{\mathrm{KL}}(P_j\Vert P_k)
 =\E_0[T\tanh T\,(1-\widetilde q_{I,j}\widetilde q_{I,k})].
\]
Each column has weight $\omega\tanh 1$ in this formula. The remaining
entries follow from the marginals and independence of the fifth
entry. This proves all the matching claims.

\paragraph{Coordinates.}
From now on divide increments and threshold by $C$. Write $b=B/C$
and $S$ for the normalized cumulative evidence. Put
\[
\begin{gathered}
 \barS=((S_1+S_2)/2,S_3,S_4),\qquad L=\tfrac13\one^\top \barS,\qquad
 H=S_1-S_2,\qquad Y=S_5-L,\\
 \barS-L\one=Z_1d_1+Z_2d_2,\qquad d_i=q_i-\one/3 .
\end{gathered}
\]
Every action has mean increment one in $L$, a positive average of
the first four scores. The base attains this bound on every score,
proving the rate assertion. The following properties follow by
substitution. All jumps are bounded by a fixed constant.
\begin{itemize}
\item Only transfers move $H$, with zero mean and positive variance.
Their mean planar increments contain a neighborhood of zero in
their convex hull. The base leaves $Z$ fixed.
\item Only repairs have nonzero $Y$ drift, equal to $\beta=1/(4C)>0$.
Every action has positive $Y$ variance by the independent last entry.
\item A repair adds $(T/C)\zeta e_I$ to $Z$. The covariances are positive multiples of
$\diag(1,\eta^2)$ and $\diag(\eta^2,1)$, where
\[
 \lambda=\frac{\omega(1-z)+(1-\omega)t^2 z}{\omega+(1-\omega)t^2}\ge\tfrac12,
 \qquad \eta=\sqrt{(1-\lambda)/\lambda}.
\]
\end{itemize}
The map from $S$ to $(L,H,Z,Y)$ is invertible since $d_1,d_2$ span the centered plane.

\subsection{The planar calculation}\label{sec:plane}
For $0<\eta\le1$, set $\eta_*=\min(\eta,1/\sqrt3)$ and
\begin{equation}\label{eq:power}
 p=1-\frac{\arctan \eta_*}{\arctan(1/\eta_*)}\in[1/2,1),
 \qquad \xi=\frac{1-p}{4}.
\end{equation}
We will prove the order $b^\xi$. For any requested
$\xi\in[\xi_0,1/8]$ choose $\eta=\tan(2\pi\xi/(1+4\xi))$.
Indeed $(1-\omega)t^2/\omega=t\tanh1/\tanh t\to\infty$, so a single large
$t$ allows every required $\lambda=1/(1+\eta^2)$ with $z$ strictly
interior. At $\xi=1/8$ one can also use $z=1/2$.

For $x\in\R^2$ let $u=\max_i|x_i|$, $v=\min_i|x_i|$ and
\[
             \Phi(x)=\Re (u+\mathrm i v/\eta_*)^p,\qquad \Phi(0)=0 .
\]
In polar coordinates $(R,\theta)$ for $(u,v/\eta_*)$, the principal
power gives the classical wedge profile $R^p\cos(p\theta)$
\citep{VW1985,daCosta2025}. Since $p\arctan(1/\eta_*)<\pi/2$, we have $\Phi\asymp |x|^p$. On $x_1>x_2>0$
we have $\Phi_{11}+\eta_*^2\Phi_{22}=0$ and $\Phi_{11}\le0$,
since $(2-p)\arctan(1/\eta_*)=\pi/2$. Thus for each available
covariance $\Gamma$, $\tr(\Gamma D^2\Phi)\ge0$. When $p>1/2$
the minimum is zero, attained as in Figure~\ref{fig:switch}.
For $p=1/2$, the inequality uses $\eta\ge \eta_*$ and $\Phi_{22}\ge0$.
At the diagonal the first derivatives agree because
$\tan((1-p)\arctan(1/\eta_*))=\eta_*$. Both pure second derivatives
vanish there, and reflection preserves the mixed one. At the axes
the real part is even in the smaller coordinate. Consequently the
Hessian is Lipschitz on compact annuli, including across the seams.

\begin{lemma}[Bounded jumps]\label{lem:jump}
There is a constant $K_0$ such that
$F_-=(\Phi-\log(1+\Phi)-K_0)_+$ is submean on every repair.
For $p>1/2$, $F_+=\Phi+\log(1+\Phi)$ is supermean outside a
fixed ball on the minimizing repair. These statements concern the
actual discrete increments.
\end{lemma}
\begin{proof}
At $R=|x|\gg1$, put $\Delta=\Phi(x+\Delta Z)-\Phi(x)$.
Uniform Taylor expansion on rescaled annuli gives
\[
 \E\Delta=\tfrac12\tr(\Gamma D^2\Phi)+O(R^{p-3}),\qquad
 \E\Delta^2\ge c R^{2p-2}.
\]
For the latter use $\Delta=\nabla\Phi\cdot\Delta Z+O(R^{p-2})$,
positive definiteness and $x\cdot\nabla\Phi=p\Phi$. The scalar maps
$s\mapsto s\mp\log(1+s)$ have positive derivatives at large $s$ and
second derivatives $\pm(1+s)^{-2}$. Along the jump $s\asymp R^p$,
so the signed second-order gain has magnitude at least $c R^{-2}$.
It dominates $O(R^{p-3})$ since $p<1$. Take $K_0$ large enough to
activate $F_-$ only in this region. Clipping below at zero helps.
\end{proof}

If only one repair remains, whiten its covariance. The same proof
then uses $\eta=1$ and $p=1/2$, with no switching.

\subsection{A lower bound for every adaptive policy}\label{sec:lower}
Work under truth zero. Let $\tau$ be any integrable certificate,
$S_{\tau,j}\ge b$ for all $j$. Constants $K,c>0$ may vary from line to line. Write $\scaleB=\sqrt b$, $\Ex=\Ex(\tau)=1+\E\tau-b$, and let $N_n,J_n$
count transfers and repairs through time $n$, with $N=N_\tau$ and $J=J_\tau$. Since $L_n-n$ and $H_n$
are martingales,
\begin{equation}\label{eq:terminal}
 \E(L_\tau-b)=\Ex-1,\quad
 \E(|Z_\tau|+|H_\tau|+(Y_\tau)_-)\le K\Ex,\quad
 \PP(N\ge m)\le K\Ex/\sqrt m\quad(m\ge1).
\end{equation}
Indeed the first four surpluses are bounded by fixed multiples of
$L_\tau-b$, as is $(Y_\tau)_-$. Stop $H$ on reaching modulus
$\sqrt m$ or at $\tau$. Its stopped first moment is at most $K\Ex$
by Jensen, hence its second moment is at most $K\Ex\sqrt m$ by
bounded overshoot. Isometry bounds the expected transfer count to
this stop by the same order. Add the exit probability and apply
Markov. All stopped centered sums here are $L^2$ bounded up to
$\tau$ by bounded jumps and integrability.

\paragraph{A necessary excursion.}
For the excursion alone assume $\Ex=o(\scaleB^{1/4})$. This weaker premise
also applies to the preassigned lists of Section~\ref{sec:list}. The centered martingale $W_n=Y_n-\beta J_n$ has
conditional variance per step bounded below. For a deterministic
$n=\lfloor cb\rfloor\le\tau$ by bounded jumps, $\E W_n^2\ge c'b$
and $\E W_n^4\le Kb^2$ by bounded martingale concentration.
Thus $\E|W_\tau|\ge\E|W_n|\ge c'\scaleB$ by Jensen and interpolation.
Centering and $\E W_\tau^2\le K\E\tau=O(\scaleB^2)$ give
$\PP(W_\tau\le-c\scaleB)\ge c$ by Cauchy--Schwarz on the negative part.
Indeed $\E(W_\tau)_-=\E|W_\tau|/2$ and
$\E(W_\tau)_-\le t\scaleB+(\E W_\tau^2)^{1/2}\PP(W_\tau\le-t\scaleB)^{1/2}$.
Choose $t>0$ small. On this negative event either $J\ge t\scaleB/(2\beta)$
or $(Y_\tau)_-\ge t\scaleB/2$. The second alternative has probability
$O(\Ex/\scaleB)=o(1)$ by \eqref{eq:terminal}, so $\PP(J\ge c\scaleB)\ge c$.

Write $\Zrep_n$ for the sum of planar increments on repairs alone.
Stop this martingale at radius $\alpha\sqrt{\scaleB}$ or $\tau$.
The expected repair count to this stop is at most
$K(\alpha\sqrt{\scaleB}+1)^2$ by isometry, since each repair has positive
variance trace. On paths missing the radius the stopped count equals
$J$. Hence $\PP(J\ge c\scaleB,\text{ miss})\le K(\alpha\sqrt{\scaleB}+1)^2/(c\scaleB)$.
Choose $\alpha$ small and then $\scaleB$ large to retain positive hit probability. Since $\sup_{n\le\tau}|Z_n-\Zrep_n|\le KN$
and for every fixed $\varepsilon>0$
\[
 \PP(N>\varepsilon\sqrt{\scaleB})\le K_\varepsilon \Ex \scaleB^{-1/4}=o(1)
\]
by \eqref{eq:terminal}, we obtain
\begin{equation}\label{eq:visit}
                   \PP\{\max_{n\le\tau}|Z_n|\ge c\sqrt{\scaleB}\}\ge c .
\end{equation}

\paragraph{A large cutoff.}
For the adaptive lower bound suppose $\Ex=o(b^{(1-p)/4})$ along a sequence,
which implies the preceding premise since $p\ge1/2$.
Stop at $T$, the first of $\tau$, $n_0=\lceil2b\rceil$ and
$|Z|\ge R \scaleB$, with $R$ a large fixed constant. Then
\begin{equation}\label{eq:early}
                      \PP(T<\tau)\le K\Ex/\sqrt{\scaleB} .
\end{equation}
First, $\E[(L_{n_0}-b)\ind_{\{\tau>n_0\}}]\le \Ex-1$ by the
unit drift and $L_\tau\ge b$. Indeed on $\{\tau>n_0\}$ the conditional
expected increase after $n_0$ is $\E[\tau-n_0\mid\mathcal F_{n_0}]$.
Except on a set of probability
$O(e^{-cb})$, $L_{n_0}\ge 3b/2$ by concentration (extend with
base draws). Its negative contribution is bounded by $Kb$ times
that exceptional probability. Hence $\PP(\tau>n_0)\le K\Ex/b$.
Let $E=\{|Z_T|\ge R\scaleB\}\in\mathcal F_T$, including ties with either
other stop. Then $\{T<\tau\}\subseteq E\cup\{\tau>n_0\}$.
On $E$ a displacement of at least $R\scaleB/3$ must come from later repairs
unless $\tau>n_0$, $KN\ge R\scaleB/3$ or $|Z_\tau|\ge R\scaleB/3$.  Since
$T\le\tau\wedge n_0$, conditional isometry gives
\[
 \E[|\Zrep_{\tau\wedge n_0}-\Zrep_T|^2\mid\mathcal F_T]
 =\E\left[\sum_{T<k\le\tau\wedge n_0}
       \E[|\Delta \Zrep_k|^2\mid\mathcal F_{k-1}]
       \,\middle|\,\mathcal F_T\right]\le K n_0.
\]
In particular,
\[
 \PP(E,\ |\Zrep_{\tau\wedge n_0}-\Zrep_T|\ge R\scaleB/3)
 \le \frac{9K n_0}{R^2 \scaleB^2}\,\PP(E).
\]
The factor $\PP(E)$ comes from integrating the conditional bound
over $E$. The exceptions involving
$N$, $\tau$ and $Z_\tau$ are bounded unconditionally.
As $n_0/\scaleB^2$ is bounded, this gives
\[
 (1-K/R^2)\PP(E)\le
 \PP(\tau>n_0)+\PP(KN\ge R\scaleB/3)+\PP(|Z_\tau|\ge R\scaleB/3).
\]
Here $K$ in the transfer term bounds one planar transfer jump.
Choose $K/R^2<1/2$ and apply \eqref{eq:terminal}. This proves
\eqref{eq:early} without estimating a return time.

\paragraph{Paying for transfers.}
On the capped domain set
\[
 \rho(z)=\rho_0+\epsilon \scaleB^{1/2-p}F_-(z),\qquad
 Q(H,\rho)=\max_{|v|\le1}\{vH+(1-v^2)\rho/2\}.
\]
The function $Q$ is convex, nondecreasing in width and $1/2$-Lipschitz
in width, with $\max(|H|,\rho/2)\le Q\le |H|+\rho/2$. It is submean on
repairs by Lemma~\ref{lem:jump} and unchanged on base draws.

For a transfer with $|H|<\rho$ freeze the width. Twice $\rho$ times
the expected gain equals
\[
       \E[(\Delta H)^2]-\E[(|H+\Delta H|-\rho)_+^2]\ge c .
\]
Indeed $Q=|H|+(\rho-|H|)_+^2/(2\rho)$, and for $\rho_0$ larger than the jump
bound only the outward sign can overshoot. Both signs have positive
second moments on each of finitely many transfers. The possible
width change obeys
\[
 |\Delta \rho|\le K\epsilon\scaleB^{1/2-p}(1+|Z|)^{p-1},\qquad
 \rho|\Delta \rho|\le K_R(\rho_0\epsilon+(\epsilon)^2)
\]
by the gradient bound off a ball, bounded values on that ball,
$2p\ge1$ and $|Z|\le R\scaleB+O(1)$. In detail, the quadratic term
uses $\scaleB^{1-2p}(1+|Z|)^{2p-1}\le K_R$, also at $p=1/2$.
Fix $R$ first, then $\rho_0$ above the jump bound, and finally $\epsilon>0$
so the loss $|\Delta \rho|/2$ is smaller than the frozen gain. For $|H|\ge \rho$ use Jensen on $|H|$.
This argument allows arbitrary dependence within a transfer.

Consequently $Q_n=Q(H_n,\rho(Z_n))$ stopped at $T$ is a submartingale.
Put $\sigma=T\wedge\inf\{n:|Z_n|\ge c\sqrt{\scaleB}\}$ with the radius
in \eqref{eq:visit}. By \eqref{eq:early}, $\PP(|Z_\sigma|\ge c\sqrt{\scaleB})$
is bounded below. On this event $Q_\sigma\ge \rho(Z_\sigma)/2
\ge c'\scaleB^{1/2-p}\scaleB^{p/2}$. Since $\sigma\le T\le n_0$,
$\E Q_T\ge\E Q_\sigma$ with no conditioning on the visit.
For the opposite bound, $\E|H_T|\le K\Ex$, early widths are
$O(\sqrt{\scaleB})$, and at certification $\rho\le K(1+|Z_\tau|)$.
Optional sampling and \eqref{eq:terminal}--\eqref{eq:early} give
\[
                         c b^{(1-p)/4}\le\E Q(H_T,\rho(Z_T))\le K\Ex ,
\]
a contradiction. Here $Q_\sigma\ge0$ on paths without a visit.
On $\{T<\tau\}$ the width contributes at most
$K\sqrt{\scaleB}\,\PP(T<\tau)\le K\Ex$. The contribution of $|H_T|$ is bounded
unconditionally by Jensen, so it incurs no additional cutoff factor.
This also covers $p=1/2$ with no integration
of a borderline moment tail.

\subsection{A policy attaining the power}\label{sec:upper}
First let $p>q=1/2$. Starting from planar state $x$, use the
minimizing repair until the ball in Lemma~\ref{lem:jump} is reached
or $n$ steps have elapsed. The terminal state $Z'$ satisfies
\begin{equation}\label{eq:wait}
              \E_x |Z'|^q\le K\{1+(1+|x|^p)n^{(q-p)/2}\}.
\end{equation}
Indeed the stopped $p$-moment is at most $K U$, $U=1+|x|^p$,
by the supermean function $F_+$. When $|x|<\sqrt n$, stop also at
radius $\sqrt n$. The exit probability is at most $KU n^{-p/2}$
by the same supermean estimate at the earlier stop. Write $\sigma$ for
this doubly stopped duration. Bounded overshoot and the positive lower
bound on conditional variance trace give
\[
 c\E_x\sigma\le\E_x|Z_\sigma|^2-|x|^2
 \le\E_x|Z_\sigma|^2
 \le(\sqrt n+K)^{2-p}\E_x|Z_\sigma|^p\le K U n^{1-p/2}.
\]
Here $Z_0=x$ and the first inequality is isometry.
If the original walk misses, it either exited the larger disk or the
doubly stopped duration equals $n$. Markov gives miss probability $O(U n^{-p/2})$ for the
original wait by including all spatial exits. This probability
bound is trivial for larger initial states. Apply H\"older to the
original stopped $p$-moment on a miss $D_n$. Explicitly,
\[
 \E_x[|Z'|^q\one_{D_n}]
 \le (KU)^{q/p}\PP_x(D_n)^{1-q/p}
 \le K U n^{(q-p)/2}.
\]
A hit has bounded cost.
For $p=q$ simply set $Z'=x$.

\paragraph{One block.}
For successive $h=b,b/2,b/4,\ldots$ above a large constant,
enter with $b-L=h+O(1)$ and virtual $H=Z=0$. Keep actual $L$
throughout. We may subtract any nonnegative amount from the virtual fifth score,
since this only lowers that score. The initial state is zero. Fix $n=\lfloor c h\rfloor$ with
$c$ small. The first three operations have separate budgets of $n$
draws each. Reject a plan exceeding its budget before executing it.
\begin{enumerate}
\item For entry value $y$ of virtual $Y$, take
$k=\lceil y_-/\beta\rceil$ repairs of the first available type.
Subtract $y+k\beta\ge0$ from the virtual fifth score. The remaining
virtual $Y$ is the sum of centered increments in this operation.
Let $x$ be the resulting planar error.
\item Use \eqref{eq:wait} with deadline $n$, subtracting $\beta$
from the virtual fifth score on each draw. This subtraction has
no effect on the planar walk.
\item Given $Z'$, choose $m=\lceil K|Z'|\rceil$ transfers, independently
from a mixture with mean planar increment $-Z'/m$ (skip for zero).
The convex hull property ensures feasibility. Their expected total
change in $(H,Z,Y)$ is $(0,-Z',0)$. Use this total in the virtual
state and charge the norm of the discarded centered vector. Its
conditional expectation is at most $K\sqrt m$ by isometry.
\item Fill with base draws to $L\ge b-h/2$. Cap the whole block
at $\lceil K_b h\rceil$ draws, for large $K_b$.
\end{enumerate}
The first three operations cannot reach the next level by bounded
jumps and the choice of $c$. Thus a completed block has the required
entry values for its successor. Stop the schedule on rejection, cap
failure or reaching the last level. Finish the actual certificate
using the base. From maximum positive deficit $d$ this costs
$O(1+d)$ in expectation by summing the bounded concentration tail
at times $l>2d+1$. The actual deficit is bounded by the virtual
one plus a fixed multiple of all charges by the linear change of
coordinates and the direction of the discards. To see the comparison
pathwise, write $T_1$ for the inverse coordinate map restricted to
changes with $\Delta L=0$, and let $\varepsilon_i$ be realized minus requested
$(H,Z,Y)$ increments in transfer plan $i$. At every completed operation,
including the last one before an interruption,
\[
 S^{\mathrm{act}}-S^{\mathrm{virt}}=d_5\mathbf e_5+T_1\sum_i \varepsilon_i ,
\]
where $d_5\ge0$ is the cumulative fifth-score disposal and $\mathbf e_5$
is the fifth unit vector in score space. Indeed, on a transfer plan the two
records have the same realized $\Delta L$. Their other increments differ
by $\varepsilon_i$, so their fifth-score increments differ by
$\varepsilon_{i,Y}$ since $S_5=L+Y$. On a repair they differ only by the
disposal, and on a base they agree. Adding these identities proves the
formula also on rejection, since a rejected plan contributes no draws.
Only the virtual record drives decisions.

\paragraph{Accounting.}
Expectations for each operation include its reach indicator. At entry,
$\PP(\text{reach},|y|>u)\le K\exp(-c'u^2/h)$, since on a completed
preceding block $y$ equals the centered sum for that block omitting
the paid transfers. Stop the sum also on failure and pad with zeros
to the deterministic cap. In step 1 the initial lead cancels exactly
against the disposal, even for $k=0$. In step 2 the decision to take
the next repair is predictable, and the centered $Y$ increment has mean
zero before observing its planar component. In particular, we never
condition on whether that component will enter the ball. In step 3 virtual $Y$ is
constant despite the change in actual $L$. The fill uses centered $Y$
increments. To state the sum precisely, let $\mathcal F_{l-1}$ denote the pre-draw
history in a block. Let $I_l$ indicate a draw in steps 1, 2 or 4, and put $I_l=0$ after
the block ends. These indicators are predictable. With $Y$ increments
taken before disposal, the stopped sum
\[
 \sum_{l=1}^{\lceil K_b h\rceil}
 I_l\big(\Delta Y_l-\E[\Delta Y_l\mid\mathcal F_{l-1}]\big)
\]
equals the next entry lead on success. The concentration bound uses the
whole padded sum, without conditioning on success.
The initial $y$ is zero. This gives
$\E k\le K\sqrt h$ and $\E|x|^p\le Kh^{p/4}$ by conditional isometry.
By \eqref{eq:wait}, the expected charge is at most
\[
              K(1+h^{p/4}h^{(q-p)/2})=K(1+h^{(1-p)/4}).
\]
It has the same bound without a wait when $p=q$. The sum over
the blocks is $O(b^\xi)$ since $\xi>0$ is fixed. Explicitly the geometric sum
is at most $b^\xi/(1-2^{-\xi})$, and $h^\xi\ge1$ absorbs the
constant charge. This is a fixed-model estimate.

Each interruption has probability $O(e^{-c'h})$. For $k$ use the
entry tail, for $m$ use concentration of the stopped centered
planar sum over at most $2n$ draws, and for the fill use unit
common drift. In detail, if $J_L$ bounds the absolute common jump,
take $3c J_L<1/4$ and the smallest level large. At fill entry the
remaining distance is positive and at most $2h$, and at least
$(K_b-3c)h$ draws are available. Extend the base sequence beyond a hit
and use concentration at the cap with $K_b>3c+4$.
If $I_h$ denotes interruption in this block and $d_h$ the maximum
positive virtual deficit there, bounded jumps and the caps give
$d_h\le K(h+|y|)$ on $I_h$. A disposal in step 1 costs at most
$|y|+n\beta$, and the virtual change in an admitted transfer plan
is $O(n)$. Thus
\[
 \E[d_h\one_{I_h}]\le
 K\big(h\PP(I_h)+(\E[|y|^2\one_{\mathrm{reach}}]\PP(I_h))^{1/2}\big)
 \le K(h+\sqrt h)e^{-c''h}.
\]
Summing over dyadic levels costs $O(1)$. At the final bounded level
the entry tail and bounded targets give bounded expected deficit. Finally the expected draw count through
the schedule equals expected $L$ at its end by optional sampling
and is at most $b+O(1)$. This proves the certificate upper bound.

\subsection{Identification and minimax cost}\label{sec:test}
The deficit argument in Section~\ref{sec:model} applies with base
completion alone, so extending a test to a certificate at bounded
expected cost preserves any repair list.

For the upper bound, use a fixed transfer for $\lceil K\log B\rceil$
pilot draws and choose the maximum likelihood candidate. Pairwise
separation and bounded concentration give error at most $B^{-4}$
for large $K$. Restart evidence from zero and try to certify this
candidate against all five rivals at threshold $B+\log 10$.
For zero use Section~\ref{sec:upper}. For a nonzero candidate use
a fixed transfer. Under that truth all five drifts exceed $C$ in
original units, so its expected certificate duration is at most
$(1-c_0)b$ for some fixed $c_0>0$ and large $b$, by summing
concentration tails. Cap this stage at $\lceil B^2\rceil$ draws.
On failure use fresh fixed-transfer draws until any truth certifies
at the same threshold. This last stage costs $O(B)$ in expectation
under every truth.

In each of the two certification stages, a wrong declaration requires
one of five false likelihood ratios to cross $10e^B$. The maximal
inequality gives total error at most $e^{-B}$. A correct pilot
leads to restart with probability $O(1/B)$ by Markov. A wrong one
costs $O(B^2)$ conditionally. The pilot costs $O(\log B)=o(B^\xi)$,
so both objectives have the claimed order.

\subsection{The exponent for one or two extreme covariance rays}\label{sec:cone}
The exponent depends only on the planar covariances under the
following conditions on the target increments.

\begin{corollary}[Two extreme rays]\label{cor:cone}
Use the coordinates in Section~\ref{sec:family} and a finite menu
of bounded increments with $\E\Delta L=1$. Within-draw dependence
is arbitrary. Suppose the following table holds, where zero in
the first two columns means pathwise zero.
\[
\begin{array}{@{}llll@{}}
\toprule
 &\Delta H&\Delta Z&\E\Delta Y\\
\midrule
\text{Base}&0&0&0\\
\text{Transfer}&\text{centered, positive variance}&
       \text{means positively span }\R^2&0\\
\text{Repair }j&0&\text{centered, covariance }\Gamma_j\succ0&
       \beta_j\ge0\\
\bottomrule
\end{array}
\]
Assume there is a base, every base has positive $Y$ variance, some $\beta_j>0$,
and the cone of the repair covariances has at most two extreme
rays. Let $\kappa$ be the ratio of the larger to the smaller
generalized eigenvalue of their generators, taking $\kappa=1$
for a single ray. Then the optimal expected certificate duration
minus $b$ has order
\[
 b^{\xi(\kappa)},\qquad
 \xi(\kappa)=\min\left\{\frac18,\frac{\arctan(\kappa^{-1/4})}
                                      {4\arctan(\kappa^{1/4})}\right\}.
\]
In particular the eighth-root order holds exactly for $\kappa\le9$.
\end{corollary}
\begin{proof}
Whiten one generator and diagonalize the other to
$\lambda_1\le\lambda_2$. Scaling coordinate $i$ by $\lambda_i^{-1/4}$
gives the pair of Section~\ref{sec:plane} up to positive factors, with
$\eta=\kappa^{-1/4}$. Invertibility preserves norm comparisons. Each extreme
ray is attained by finiteness, and linearity gives the trace inequality
for the whole cone. For a single ray use whitening alone and $\eta=1$.

Only the forced count needs care. At the deterministic time $n$
used in Section~\ref{sec:lower}, if expected base count is at least
$n/2$, the martingale $W=Y-\sum_j\beta_j J_j$ has second moment
at least $c b$ there. Repeat that proof using
$\sum_j\beta_j J_j\le(\max_j\beta_j)J$. Otherwise boundedness of
the count by $n$ forces at least $n/4$ nonbase draws with probability
bounded below. The transfer tail then gives the same required repair
count. For the upper bound use a fixed repair with $\beta_j>0$
in the first operation (using this $\beta_j$ in the rounding and disposal) and discard the actual selected mean $\beta_j$ on each
subsequent waiting draw. Every other estimate is unchanged.
\end{proof}
The waiting policy uses the one-sided drift assumption.

\subsection{The cost of a preassigned repair sequence}\label{sec:list}
Return to the explicit menu of Section~\ref{sec:family}. Fix an infinite repair list before observing data. It may depend on $B$ and
private randomness. The $j$th repair must consume entry $j$.
Skipping entries based on observations would allow an alternating
list to implement any adaptive choice. Base and transfer decisions, timing and stopping
remain adaptive. Section~\ref{sec:upper} without waits works for
any such list. In step 1 take the next $k$ entries. Their common drift
and bounded centered planar second moments give the same estimate. This gives $O(b^{1/8})$.

Suppose $\Ex=o(b^{1/8})$ along a sequence of certificates. The forced
count in Section~\ref{sec:lower} gives $\PP(J\ge c\sqrt b)\ge c$.
Given the list, pre-generate independent repair samples through
infinite time, and denote the planar sum of the first $m$ by $U_m$.
From \eqref{eq:terminal}, $|U_J|\le|Z_\tau|+KN$ gives
$\PP(|U_J|\ge R)\le K\Ex/\sqrt R$ for $R\ge1$.

\paragraph{A uniform small-disk estimate.}
For each fixed $0<s\le1$, any sum $X$ of $j$ consecutive fresh
planar repair jumps satisfies, for sufficiently large $j$ depending on $s$,
\[
 c s^2\le\PP(|X|\le s\sqrt j)\le
             \sup_y\PP(|y+X|\le s\sqrt j)\le K s^2.
\]
The constants $c,K$ are uniform in the list and $s$.
The minimum admissible $j$ may depend on $s$. Indeed along a
subsequence the frequency of the first label converges. By the
ordinary central limit theorem applied to each independent label
sum (negligible counts vanish in mean square), $X/\sqrt j$ has a
Gaussian subsequential limit with eigenvalues bounded above and
away from zero uniformly. Such densities are bounded above globally
and below on the unit disk. Scaled centers have a convergent subsequence
or escape to infinity, in which case tightness suffices. Disk boundaries
have zero limiting mass. This proves the estimate by contradiction.

From an arbitrary start a fresh list walk hits radius $s\sqrt m$
or less during steps $[m/2,3m/2]$ with probability at most $\theta$,
for any prescribed $\theta>0$, a suitably small $s=2^{-\ell/2}$,
and all large dyadic $m$. Indeed the expected visits within $2s\sqrt m$
in $[m/2,3m]$ are at most $Kms^2$ by the upper estimate, using the
single relative radius $2\sqrt2\,s\le1$ throughout. After
the first such hit of the smaller disk, each disjoint lag band
$[2^{-i}m,2^{1-i}m)$, $i=1,\ldots,\ell$, contributes at least
$c m s^2$ expected visits conditionally. Use the lower estimate
with relative radius $s2^{(i-1)/2}$, so the displacement stays
within $s\sqrt m$ at the lag being counted. All radii used are
fixed before taking $m$ large. Indeed for a lag $j$ in band $i$,
$s2^{(i-1)/2}\sqrt j\le s\sqrt m$, and the band has $2^{-i}m$
lags. Multiplying by the lower probability $cs^2 2^{i-1}$ gives
the stated contribution. The list need not be stationary, since
the estimate is uniform in its suffix after the hit. More precisely,
condition on each possible first hit time in the window and the walk
through that time, then apply the estimate to the unused independent
increments for that fixed suffix. The hit
probability is at most $K/\ell$.

\paragraph{Counting repairs.}
Set $u_m=\PP(J\ge m)$. On $m\le J<2m$ either $|U_J|\ge s\sqrt m$
or, after reaching repair $m/2$, the extended walk hits the small disk
in the stated time window. Future repair samples are fresh given the
list and the past at that repair. Apply the hit bound only after
reaching it. In particular do not condition the future walk on
$J\ge m$ or $J<2m$. Its extension is available even on trajectories
where the policy requests no more repairs. Use the unconditional
terminal tail to get
\[
 u_m\le u_{2m}+K_s \Ex m^{-1/4}+\theta u_{m/2}.
\]
The supremum of $m^{1/4}u_m$ over dyadic $m\ge1$ is finite for
each integrable policy. Take $2^{-1/4}+2^{1/4}\theta<1$. Multiplying
by $m^{1/4}$ and taking the supremum gives a bound $K\Ex$, absorbing
the finitely many small scales by $\Ex\ge1$. At a dyadic scale just
below $c\sqrt b$ the forced count gives $\Ex\ge c'b^{1/8}$, a
contradiction. The testing reduction in Section~\ref{sec:test} uses no
additional repairs. This completes the proof of Theorem~\ref{thm:main}.\proofend

\section{Second-order bounds and the optimal excess}\label{app:literature}
\subsection{Proof of Proposition~\ref{prop:gauss}}\label{sec:gproof}
In the normalized units of Section~\ref{sec:model} let $\Psi(z)=\max_{w\in\W_0}(-w^\top z)$.
The plan $\ell$ permits fractional draws of every action, including those
with zero allocation weight.

\paragraph{The first restriction.}
The dual polytope $\{y\ge0:A^\top y\le\one\}$ is compact by
distinguishability and has maximizing face $\W_0$ at $\one$.
All other vertices lose a fixed amount there, so
$\ell(b\one-z)=b+\Psi(z)$ for $|z|\le cb$. Gaussian tails give
\begin{equation}\label{eq:fluid}
 \E\ell(b\one-\sqrt b\,G_\pi)=b+\sqrt b\,\gamma(\pi)+O(e^{-cb}),
 \qquad
 \gamma(\pi)\asymp\sqrt{\E|\Pi_0G_\pi|^2}.
\end{equation}
Indeed $\Psi(z)+w^\top z\asymp|\Pi_0 z|$ by a relative ball at
$w\in\ri\W_0$. For the Gaussian first moment project onto a largest
eigendirection for the lower bound and use Jensen for the upper bound.

Since $\E|\Pi_0 G_\pi|^2$ is the allocation average of nonnegative
projected variance traces, the first restriction succeeds exactly when $\min_{\mathcal P}\gamma=0$. If also
$\max_{\mathcal P}\gamma=0$, every removed action has zero weight in
every optimum. Add $\epsilon$ times total removed weight to the objective
$t$ of maximizing $t$ over $0\le t\one\le A\pi$, $\pi\in\Delta(\M)$.
For small $\epsilon>0$ the optimum stays one by finiteness of the vertices.
Indeed the feasible set is compact and every maximizing vertex at
$\epsilon=0$ has zero removed mass. By minimax the perturbed value is
$\min_{v\in\Delta_r}\max_a(v^\top\mu_a+\epsilon\one_{\{a\notin\M_1\}})$.
A minimizer is in $\W_0$ and is strictly slack on all removed actions.
Thus $\W_0$ and $\W_1$ agree locally there, hence have equal affine hulls.
Stabilization gives bounded excess. By Section~\ref{sec:powers}, whose
first two bounds hold in any dimension, divergent $o(\sqrt b)$ excess
requires both zero and positive coefficients, forcing ties on both sides.

\paragraph{When the allocation is unique.}
If $\mathcal P=\{\pi\}$, then $V_0(B)=b+\sqrt b\,\gamma(\pi)+o(\sqrt b)$.
Reserve $h=b^{2/3}$ draws, take $\lfloor(b-h)\pi_a\rfloor$ draws per label,
and discard the deterministic surplus $(b-h)(A\pi-\one)$. This is feasible because $A\pi\ge\one$, and the learner can track
the virtual scores independently of the actual surpluses. For centered
sum $M$, the virtual deficit is $h\one-M+O(1)$. The vertex argument
prices it at $h+\Psi(M)+O(1)$ except with probability $O(e^{-c b^{1/3}})$,
when the cycle costs $O(b)$ conditionally. Round the plan up using
nonnegative means. Cycle completion of its fresh noise costs $O(\sqrt h)$
in expectation. The central limit theorem and bounded second moments
of $M/\sqrt b$ give the upper bound.

Conversely, a certificate within one draw of optimality has
$\tau-b\ge\Psi(M_\tau)$ and $\E|M_\tau|^2=O(b)$. Indeed $b\le w^\top S_\tau\le\tau+w^\top M_\tau$
for every $w\in\W_0$. The moment bound follows from stopped isometry and $\E\tau=O(b)$ from the upper bound.
Thus $\E(b-\tau)_+=O(\sqrt b)$ and $\tau/b\to1$ in $L^1$ by the upper bound.
Counts satisfy $AN\ge b\one-M_\tau$.
Every subsequential limit of the normalized counts must be optimal,
since $M_\tau/b\to0$ in probability and the total weight tends to one.
Hence $N/b\to\pi$ in probability
by compactness and uniqueness. In independent action streams replace
counts by $\lfloor b\pi_a\rfloor$. The maximal inequality on forward and
backward windows of length $\lceil\varepsilon b\rceil$ about these indices
(truncated at zero for a backward window) bounds
the probability of a change exceeding $\lambda\sqrt b$ by
$O(\varepsilon/\lambda^2)+o(1)$, including the probability of leaving the windows.
Let $\varepsilon\downarrow0$. Then $M_\tau/\sqrt b\Rightarrow G_\pi$.
Since $|\Psi(z)|\le |z|$, the stopped second moment bound makes
$\Psi(M_\tau)/\sqrt b$ uniformly integrable. Taking expectations and
using \eqref{eq:bridge} gives the lower bound.\proofend

\subsection{Comparison with sequential testing bounds}\label{sec:neighbours}
\paragraph{The Gaussian price.}
\citet[Theorem~4.4]{Keener1984} studies the minimum expected cost
$R(s)$ of steering a random walk from $s$ into the nonnegative
orthant. With unit costs and our normalized increments, $R(-b\one)$
is exactly the certificate value. His deterministic cost $R_d(s)$
equals $\ell(-s)$, and the plan $b\pi$ gives covariance
$b\sum_a\pi_a\Sigma_a$. His approximation therefore reads
\[
 R(-b\one)=\E\ell(b\one-\sqrt b\,G_\pi)+o(\sqrt b).
\]
Equation~\eqref{eq:fluid} expresses its coefficient in dual coordinates.
Keener's Theorem~2.1 uses this approximation to expand Bayes risk
to $o(\alpha\sqrt{-\log\alpha})$ as the cost scale $\alpha$ vanishes.

Keener assumes finite second moments, positive mean coordinates and
regularity, defined on p.~515 as uniqueness of the optimal time vector
at every starting point. With bounded increments we allow zero mean
coordinates and need uniqueness only at $\one$ for the expansion.
For example, take means $(1,1),(3/2,1/4),(5/4,5/8)$.
Only the first column has average one, so it alone is optimal at $\one$.
The third column is the midpoint of the first two. For a deficit
equal to that midpoint, either representation is optimal since
$(3/5,2/5)$ prices all three columns at one.

\paragraph{Rank deficiency and the choice of allocation.}
In controlled discrimination, \citet[Ch.~2]{Tsitovich1993Abstract}
separates the directions spanned by the active means from their
orthogonal complement. His five-stage procedure updates its target
as the fluctuation becomes visible. Under the chapter's hypotheses, including finite fourth moments
and nonsingular covariance, Theorem~2.6.1 in the dissertation abstract
bounds the expected cost of this procedure by the linear term plus
a Gaussian correction and a constant.

For finite models, \citet[Sec.~1.2, pp.~70--72]{MalyutovTsitovich2001second}
and \citet[Sec.~1.2, pp.~277--279]{MalyutovTsitovich2010} examine the
rank of the active mean vectors under a unique optimal allocation.
In the rank-deficient case, Proposition~2 in each work states a lower
bound for every admissible strategy with relative error $o(1)$ on the
square-root term, in (7.7) and (1.7), respectively. The $O(1)$ remainders
in (7.8) and (1.8) concern a particular strategy. Both accounts refer
to the 1993 dissertation for the proof and construction.

To translate the rank condition, fix $\pi\in\mathcal P$ with support
$S$ and tight rivals $J=\{j:(A\pi)_j=1\}$. Complementary slackness gives
\[
 w_{J^c}=0,\qquad A_{J,S}^{\top}w_J=\one_S
 \qquad(w\in\W_0).
\]
Full row rank thus forces a unique dual weight and bounded excess.
With deficient rank, the decisive question at scale $\sqrt b$ is
which optimal allocations generate noise along dual contrasts.
By \eqref{eq:fluid}, $\gamma(\pi)=0$ exactly when
$\sum_a\pi_a\tr(\Pi_0\Sigma_a\Pi_0)=0$.
The sum is linear and nonnegative on $\mathcal P$.
For unbounded $o(\sqrt b)$ excess it vanishes at some optima and is
positive at others by Proposition~\ref{prop:gauss}. Thus the allocations
with zero Gaussian price form a nonempty proper face of $\mathcal P$.

\paragraph{Stabilization by drift.}
\citet[Theorems~B and~C]{LalleyLorden1986} show that policies
with uniform inward drift toward the diagonal are within a constant
of optimality when started on or near it. Their Corollary~3.2 and
the terminal bound (4.10) in the proof of Theorem~C give bounded
excess over the linear lower bound on the diagonal.
Their geometry has a simple dual interpretation. With as many actions as
rivals, unit costs and rate normalized to one,
their assumptions (1.4)--(1.6) give an invertible $A$ and a positive
vector pricing every column at one (Lemmas~3.1--3.2).
The interior cone condition gives $A\lambda=\one$ with $\lambda>0$.
The common price certifies optimality of $\lambda$, so every optimal
dual weight satisfies $A^\top w=\one$. Thus $\W_0$ is a singleton.

A related two-dimensional rule in \citet{Lalley1986} chooses the
increment law according to which side of the diagonal the walker
occupies. The two means push it back toward the diagonal. Lalley
derives the limiting entry distribution and expected passage time
for that rule. In Section~\ref{sec:six} the two repair increments in
the plane are centered on both sides of the switching boundary.
The switch reallocates variance between the two axes.

\paragraph{The shared scan and the cost of correction.}
In Section~\ref{sec:examples} the shared scan and the uniform mixture
of auxiliary settings have the same mean, violating (1.6) by equality
between disjoint mixtures. Every mean is orthogonal to the site
gap $(1,1,-1,-1)$, precluding the inward drift of (1.7) along that
direction. The scan also has zero variance there. Equation~\eqref{eq:fluid}
therefore prices its Gaussian fluctuation at $b+O(e^{-cb})$.
The optimum is $b+\Theta(b^{1/4})$ because correcting the within-site
deficits introduces fresh noise between sites.

\paragraph{Experiments with zero allocation weight.}
An experiment can help correct a fluctuation even if it plays no part
in generating it. The mean plans in \citet[Eqs.~(7.5)--(7.6)]{MalyutovTsitovich2001second}
and \citet[Eqs.~(1.5)--(1.6)]{MalyutovTsitovich2010} sum over
the $t$ experiments in the support of the optimal allocation. For the
tight rivals, this amounts to restricting $\ell$ to those experiments.
The following example prices the same fluctuation with and without
that restriction.

Take three experiments with mean columns $(1,1),(3/2,1/4),(1/4,3/2)$.
Realize each by $X_j=m_j+\operatorname{arcosh}(e^{m_j})\epsilon_j$
with independent fair signs and tilt by $e^{-X_j}$. Only the first
column attains average one across rivals, so it alone is optimal and $C=1$.
For a deficit $(u+d,u)$ with $0\le d\le5u$, the first experiment alone
costs $u+d$. With the full menu, take $u-d/5$ units of the first experiment
and $4d/5$ of the second. The cost $u+3d/5$ meets the dual bound at
$w_1=3/5$. By symmetry the third experiment helps when the other rival lags.

The interval $I$ of optimal values of $w_1$ is $[0,1]$ with the first
experiment alone and $[2/5,3/5]$ with all three. In either case the maximum
of the Gaussian linear form is its midpoint value plus
$|I|\,|G_{\pi,1}-G_{\pi,2}|/2$. The midpoint value has mean zero.
Writing $\sigma=\operatorname{arcosh}(e)$, we have
$G_{\pi,1}-G_{\pi,2}\sim N(0,2\sigma^2)$.
The same difference arises with the raw second moments in the two
propositions, since these add a common independent Gaussian shift.

By Proposition~\ref{prop:gauss} the coefficient of $\sqrt B$ in $V_0(B)$
therefore falls from $\sigma/\sqrt\pi$ to $\sigma/(5\sqrt\pi)$ when we
add the two experiments. The first-order allocation and its Gaussian
fluctuation stay fixed. The fivefold gain comes from choosing how to
correct the imbalance once its sign is known.

\paragraph{Expected counts and adaptive tests.}
For the event of reporting zero, \citet[Lemma~1]{KCG2016} gives
$\sum_a\E_0 N_a\,m_{a,j}\ge\kl(1-e^{-B},e^{-B})=B-o(1)$
for every rival and large $B$. This is the finite-rival analogue of the best-arm
lower bound of \citet[Theorem~1]{GarivierKaufmann2016}.
It permits counts $b\pi$. Equations~\eqref{eq:force}--\eqref{eq:tail}
add constraints on the probability of many corrective draws.

The relative $1+o(1)$ guarantee for the modified Chernoff test
\citep[Theorem~3, Eq.~(18)]{Nitinawarat2013} allows all four orders in
Theorem~\ref{th:five}. The finite-sample upper bound for hypothesis
elimination in \citet[Theorem~1]{LinEtAl2026elimination} includes a
$\sqrt{B\log(1+B)}$ term weighted by elimination-chain probabilities
and constants, with $B=\log(1/\delta)$. Our restrictions remove actions
from an auxiliary optimization. The policy can still need those actions.

\paragraph{Two notions of accuracy.}
For a given test, one can split its distance from the information bound as
\[
 \E_0\tau-b
 =\underbrace{\E_0\tau-V_0(B)}_{\text{gap to the optimum}}
  +\underbrace{V_0(B)-b}_{\text{excess of the optimum}} .
\]
The distinction persists even with one available experiment.
For fixed i.i.d.\ observations, \citet{Lorden1977} controls the first
kind of difference to $o(1)$ under the error constraints induced by
his tests. See \citet[Theorem~2.1(ii)]{BT2024} for the precise calibration.
Here the second difference can grow as $\sqrt B$ with a single
experiment, as the examples with tied rivals below illustrate.
Throughout our comparison we impose the common maximal error bound
$e^{-B}$.

\paragraph{Fixed observations.}
In a single-experiment example with $N(0,1)$ against $N(\pm1,1)$,
\citet[p.~781]{Tsitovich1984ru} shows that a risk correction of order
$c\sqrt{|\log c|}$ can be necessary at sampling cost $c$.
\citet[Theorems~3.1 and~3.3]{DragalinEtAl2000expansions} analyze
multihypothesis likelihood ratio procedures. With tied nearest rivals,
\citet[Theorem~2(c)]{FellourisTartakovsky2013discrete} give
$I_0\E_0T=\log A+2d_r\sqrt{\log A}+O(1)$ for their mixture and weighted
generalized likelihood ratio tests under their calibration. For synchronous
streams \citet[Theorem~4(b)]{LiuSong2026multiple} expand the minimum
expected sample size under a generalized misclassification constraint.
In their symmetric case under the stated moment conditions this gives
$B/I+h\sqrt B/I^{3/2}+O(B^{1/4+\epsilon/2})$ for $B=|\log\alpha|$,
$0<\epsilon<1/2$. The last term bounds the error after the Gaussian
correction. In the scan example the fourth root is the leading excess.

\paragraph{Stage costs and stopping decisions.}
The scales in \citet[Theorems~2.3--2.4]{Bartroff2006crossing} and
\citet[Theorems~2.1--2.2]{Bartroff2007} reflect stage and sample costs.
Here switching is free. The learner spends samples to reduce a
random imbalance while continuing to accumulate evidence.

\paragraph{The Gaussian coefficient on the optimal dual face.}
There is an exact link to the simultaneous passage formula of
\citet[Lemma~OA.1.1]{LiLiu2026}. In our normalized units take independent
labels $a\sim\pi$ for any optimal allocation. In each draw record
$Y=(w^\top X^a/C)_w$ over the vertices of $\W_0$.
For every supported label, $w^\top\mu_a=1$ simultaneously for all $w$.
The covariance of $Y_w,Y_v$ is therefore $\sum_a\pi_a w^\top\Sigma_a v$,
with no contribution from randomizing the conditional means. Let
$T_{\mathrm{proj}}$ be the first time all these sums reach or exceed $b$
simultaneously. Their lemma gives
\[
 \E T_{\mathrm{proj}}=b+\sqrt b\,\E\max_{w\in\W_0}(-w^\top G_\pi)+o(\sqrt b).
\]
The reference concerns a passage time for a fixed increment law.
With one experiment the vertices pick out the closest rivals.
The remaining scores have strictly larger drifts. By bounded concentration
they exceed $b$ at every time after $(1-\epsilon)b$ except with exponentially
small probability for small fixed $\epsilon>0$. An earlier projected hit
is also exponentially unlikely. Both passage times have second moments
$O(b^2)$ by the same tails. Thus \eqref{eq:bridge} recovers the single-experiment
expansion. With a menu, the projected inequalities relax the certificate.
Proposition~\ref{prop:gauss} identifies this coefficient for the adaptive
optimum under uniqueness. In the shared-scan allocation all projections
coincide on every draw, so bounded overshoot gives $\E T_{\mathrm{proj}}=b+O(1)$.
The fourth-root cost arises in satisfying the remaining constraints.

\paragraph{Reproduction and optimal identification.}
\citet[Theorem~2]{LiLiu2026} use repeated samples of $F$ to reproduce
any terminal experiment generated by repeated sampling of $G$.
They impose their Assumption~1, allowing coincident laws in $G$. For original expected duration $t_i$ in state
$i$, the new expected duration is at most
\[
 \rho_i t_i+A_{F,G}\sqrt{t_i},\qquad
 \rho_i=\max_{j\ne i}\frac{D_{\mathrm{KL}}(G_i\Vert G_j)}{D_{\mathrm{KL}}(F_i\Vert F_j)} .
\]
Their example in OA.1.1 fixes the divergences involving state zero
and varies those between its two rivals. Dependence changes the
square-root coefficient, making the allowance sharp in general.
In Section~\ref{sec:examples} the full tables agree, including those
rival pairs. The separating mechanism is noise from the auxiliary settings
used to correct each realized imbalance.

Proposition~OA.1.1 in their OA.1.2 reduces the allowance to $O(1)$
when each state has a unique maximizing rival. With pairwise distinct
source laws, even equality of the target KL rows makes every target
ratio one, so two or more rivals give a tie. Theorem~\ref{th:joint}
permits such ties and actions that fail to distinguish some pairs.
Its fourth-order bound compares optimal costs from every initial deficit
under adaptive choice. The learner is free to change the terminal experiment.
Corollary~\ref{cor:hull} uses that freedom to certify deletions.

\clearpage
\subsection{The role of control in the excess}\label{sec:controlcomparison}
\paragraph{An implication for allocation rules.}
Consider the menu with the shared scan and the four auxiliary settings. The expected
count constraints above admit $b$ shared scans and zero draws of every
other kind. The shared scan is the only action
in $\M_1$, and the next restriction fails. Hence the proof of
Section~\ref{sec:powers} at $i=1$ yields constants $c,p_0>0$ with
$\PP_0(N_1\ge c\sqrt b)\ge p_0$ for any sequence of certificates with
$o(\sqrt b)$ excess and all sufficiently large $b$. Here $N_1$ counts
draws from the auxiliary settings. For a test with the same excess
bound, let $R$ be the number of draws added by the completion in
Section~\ref{sec:model}. The test's own count reaches $c\sqrt b/2$ with
probability at least $p_0-\PP_0(R\ge c\sqrt b/2)=p_0-O(b^{-1/2})$.

This is also a pure exploration problem with a distinct correct answer
for each candidate model. The limiting proportions alone leave the
number of corrective draws undetermined.

\paragraph{The full error exponent region.}
With one experiment per draw, \citet[Theorem~1, Eq.~(6)]{HsuWang2025}
characterize the exponents for declaring $i$ under truths $j\ne i$
by the bounds $e_{i\mid j}\le\sum_a\pi_{i,a}D_{\mathrm{KL}}(P_i^a\Vert P_j^a)$
for some allocation $\pi_i$ per declaration. Replacing the scan preserves
this region. So does deleting either repair in Theorem~\ref{thm:main},
by moving its weight to the other repair.

\paragraph{Adaptivity within a KL group.}
For a uniform prior and error penalty $L$, \citet[Corollary~5]{NaghshvarJavidiGains2013}
give the difference in optimal Bayes risks between sequential
nonadaptive and adaptive sensing as
\[
 \left(\frac{1}{\max_\lambda\overline R(\lambda)}
              -\frac{1}{\overline R^*}\right)\log L+o(\log L).
\]
Here $\overline R(\lambda)$ is the harmonic mean over truths of their
worst-rival KL rates under a common action mixture $\lambda$.
For $\overline R^*$ each truth first optimizes its own rate.
The coefficient is therefore constant throughout the family of
Theorem~\ref{thm:main}. Under our error constraint, prescribing only
the order of the two repairs leaves the leading term unchanged and
allows adaptive timing, stopping and choice of all other experiments.
For $\xi<1/8$ this restriction alone raises the excess from
$\Theta(B^\xi)$ to $\Theta(B^{1/8})$.

\paragraph{Ordering experiments.}
In sequential anomaly identification, \citet{TF2025} prove first-order
optimality for rules that rank streams by their current likelihood
ratios subject to sampling constraints. Their concluding discussion
asks about second-order optimality of such rules. The restriction
in Section~\ref{sec:list} fixes the order of just two experiment labels.
It still permits choosing all other labels from the data. Even a list
containing both repairs infinitely often can be costly because the
learner must consume its next entry on each repair.

For homogeneous anomaly detection at a fixed horizon,
\citet[Theorem~2]{Kartik2020} bound the optimal negative log miss
probability using score quantiles and logarithmic corrections.
Their rule adapts the probes. Here we can also choose when to stop.

\paragraph{Switching costs.}
\citet{Whittle1965} allows the cost of a draw to depend on the preceding
experiment. In active testing, \citet[Theorem~6]{VS2015} recover the
leading rate without switching costs by reducing the switching
probability after taking the small-error limit, under their assumptions.
For fixed positive switching costs, \citet[Sec.~I.A, item~2,
pp.~3--4]{Mergen2026} uses a directed graph to record when sampling
one action introduces noise into the remaining sampling time of another.
For a strictly nondegenerate basic allocation, Mergen obtains bounded
excess cost for an acyclic graph and excess cost of order $\log\log B$
when the graph contains a cycle, where $B=\log(1/\alpha)$.

\begin{samepage}
The active KL block also determines the benchmark for free switching.
For such an allocation the supported actions $S$ and tight rivals $J$
have the same cardinality and the block is invertible. In our bounded,
unit-cost setting, $w_{J^c}=0$ and $A_{J,S}^\top w_J=\one_S$ then
determine $w$ uniquely. Proposition~\ref{prop:gauss} gives $V_0(B)=b+O(1)$.
In Theorem~\ref{thm:main} the first two rows of $A$ coincide and both
are tight at every optimum, since some optimal dual weight charges both.
Here the excess grows even with free switching, and choosing the next
variance direction adaptively can change its order.\par
\end{samepage}

\paragraph{Feedback in channel coding.}
For a discrete memoryless channel with positive minimum dispersion,
\citet[Theorems~2--3]{WSA2020} distinguish two cases. When capacity-achieving
input distributions have different information variances, the encoder
can use feedback to improve the second-order rate at fixed error.
If these variances agree, feedback gives no such gain.
The two repairs in our example have covariance matrices proportional
to $\diag(1,\eta^2)$ and $\diag(\eta^2,1)$ with the same proportionality
constant. The decision depends on which coordinate of the planar
error is larger in absolute value.

A second parallel concerns the cost of completing several information
requirements. For common-message broadcasting at fixed error and
average blocklength $n$, the stop-feedback bounds of
\citet[Theorem~5 and Proposition~6]{TYDPstop} give a $\sqrt n$ penalty
under their channel conditions. With full feedback in their two-user
setting, \citet[Theorem~10]{TYDPfull} achieve a shortfall of at most
$O(n^{1/3}\log n)$ by driving the two information densities toward
their average. This is an achievability bound. In our problem the
learner must simultaneously accumulate log evidence against all rivals
in a certificate. The next fluctuation is generated by the very draws
that restore balance.

\paragraph{Localization and stopping.}
\citet[Theorem~2.7]{AZ2016} bound the optimal probability of occupying
a fixed ball at a prescribed time under their hypotheses, using a
self-similar parabolic profile. Our learner can stop on first entry.
A miss at radius $R$ costs order $\sqrt R$ in noise from transfers,
so we need a stopped half-moment.

\paragraph{The angle behind the switching rule.}
For reflected walks, \citet[Theorem~2.3 and Section~5.4]{daCosta2025}
relate passage-time tails to wedge and reflection angles \citep[see also][]{VW1985}.
For $\eta\le1/\sqrt3$, the ordered coordinates $(u,v/\eta)$ lie in a
wedge of angle $\theta_0=\arctan(1/\eta)$. Symmetry at the axis selects
$R^p\cos(p\theta)$. Matching derivatives at the diagonal gives
$(1-p)\theta_0=\arctan\eta$. This calculation uses reflection to
extend a function across the seams. The discrete walk can jump across
a seam in one step.

\paragraph{From an annulus to a deadline.}
\citet[Section~6, Eq.~(6.4)]{ASS2011} use homogeneous solutions to
bound the probability of exiting a controlled diffusion's annulus
through its inner boundary. The sign convention is worth making
explicit. For $\eta\le1/\sqrt3$, set
$\mathcal F(M)=-\max_j\tr(\Gamma_j M)/2$. Our equation
$\min_j\tr(\Gamma_jD^2\Phi)=0$ gives $\mathcal F(D^2(-\Phi))=0$.
Thus $-\Phi$ has their upward-pointing sign and scaling exponent
$-p$ in their Eq.~(1.3).

For the discrete problem Lemma~\ref{lem:jump} gives a submean function
for every repair. Section~\ref{sec:lower} uses it inside a function of
both $H$ and $Z$, so transfers may interrupt a planar excursion.
For $p>1/2$ the minimizing repair also gives a supermean function
outside a ball. Stopping at an outer radius $\sqrt n$ and controlling
the time spent inside it yield \eqref{eq:wait}. Its dependence on
the initial displacement matters because that displacement is itself
the result of the previous correction. For $\eta>1/\sqrt3$ we use only
the submean bound at the cutoff and correct directly for the upper bound.

\clearpage
\subsection{Comparing values under changes of law}\label{sec:comparisonliterature}

\paragraph{Weak approximation and additive comparison.}
\citet[Theorem~2.2]{DNS2012} prove convergence of discrete upper
expectations to a continuous-time value on a fixed horizon for
continuous path functionals of polynomial growth.
\citet[Theorem~2.3, Eq.~(2.11)]{Dolinsky2012} gives an $O(n^{-1/8})$
approximation error for bounded payoffs satisfying his regularity
condition, with $n$ the time discretization parameter.

\paragraph{Nonlinear central limit bounds.}
In one dimension the recursion in \citet[Eq.~(1.4)]{Krylov2020}
optimizes over centered increment laws at each of $n$ steps.
For Lipschitz terminal data and uniformly bounded third absolute moments,
his Theorem~1.1 gives $O(n^{-1/6})$ on the normalized scale, allowing
zero lower variance. Under a positive lower variance and the representation
conditions of \citet[Theorem~1.1]{Song2026}, the bound for bounded
Lipschitz tests is $O((1+\log n)/\sqrt n)$.
To see the role of normalization, apply such a bound to
$y\mapsto f(\sqrt n\,y)/\sqrt n$ for a bounded $1$-Lipschitz payoff $f$.
Returning to the original scale multiplies the error by $\sqrt n$,
giving $O(n^{1/3})$ and $O(1+\log n)$, respectively. These rates
describe a terminal payoff at a prescribed time. The analogous rates in
Theorem~\ref{th:joint} arise from truncating a series for a hitting-time
value in arbitrary dimension.

\paragraph{Discounted control.}
\citet{ZG2024} use approximate matching of local first and second
moments to aggregate states in discounted Markov decision processes.
Our optimal expected hitting time can jump at zero. Over an unbounded
horizon, a one-step Bellman error $\epsilon$ can accumulate to order
$B\epsilon$ by the time the evidence reaches $B\one$.

\paragraph{From convolution quotients to Bellman inequalities.}
Convolution with a suitable probability law can make a signed measure
of mass one positive \citep{RS1983,Mattner1999,PST2020}. For a finite
family one can convolve the individual smoothing laws. Equation~\eqref{eq:positive}
gives a single geometric series by dominating all $D_a$ at once.
The link to control is the factorization
$D_a(I-\nu_a)=\theta_\Lambda(\nup_a-\nu_a)$. Fourth-order matching
makes the first absolute moments of the terms in $D_a$ summable despite
the moving centers. Equation~\eqref{eq:transfer} then transfers every
Bellman inequality exactly.

\paragraph{Why smoothing the increment laws would not suffice.}
In catalytic stochastic
order \citep{Fritz2024}, one adds independent noise of the same law
to the two variables and asks for stochastic dominance after smoothing.
Consider the coordinatewise order here. The increments have equal
means, so after adding common noise with finite first moment, any
ordered coupling would have zero expected gap in every coordinate.
The two smoothed laws would coincide. For bounded increments this
would force equality of the original laws as well, since the noise
characteristic function is nonzero near the origin and the increment
characteristic functions are analytic. Equation~\eqref{eq:positive}
instead makes the signed factors $I-D_a$ positive after convolution.
It leaves the increment laws free to differ.

\end{document}